\documentclass[11pt]{article}

\usepackage{amsmath,diagbox}
\usepackage{indentfirst}
\usepackage{mathrsfs}
\usepackage{amsfonts}
\usepackage{arydshln}
\usepackage{enumerate}
\usepackage{setspace}
\usepackage{amssymb,amsthm,cases}
\usepackage{amsbsy,pifont}
\usepackage{latexsym,tabularx}
\usepackage{amscd,bbm,multirow}
\usepackage{graphicx,epsfig,extarrows,dsfont,mathtools}
\usepackage[final,allcolors=blue,colorlinks=true]{hyperref}
\usepackage[normalem]{ulem}
\input xy

\usepackage{caption,subcaption} 

\usepackage{enumerate}

\numberwithin{equation}{section}
\theoremstyle{plain}
\newtheorem{theorem}{Theorem}[section]

\newtheorem{lemma}[theorem]{Lemma}
\newtheorem{proposition}[theorem]{Proposition}

\theoremstyle{definition}

\newtheorem{remark}[theorem]{Remark}

\DeclareSymbolFont{txfontsA}{U}{txmia}{m}{it}
\SetSymbolFont{txfontsA}{bold}{U}{txmia}{bx}{it}
\DeclareFontSubstitution{U}{txmia}{m}{it}
\DeclareMathSymbol{\upalpha}{\mathord}{txfontsA}{"0B}
\DeclareMathSymbol{\upbeta}{\mathord}{txfontsA}{"0C}
\DeclareMathSymbol{\upgamma}{\mathord}{txfontsA}{"0D}
\DeclareMathSymbol{\updelta}{\mathord}{txfontsA}{"0E}
\DeclareMathSymbol{\upepsilon}{\mathord}{txfontsA}{"0F}
\DeclareMathSymbol{\upzeta}{\mathord}{txfontsA}{"10}
\DeclareMathSymbol{\upeta}{\mathord}{txfontsA}{"11}
\DeclareMathSymbol{\uptheta}{\mathord}{txfontsA}{"12}
\DeclareMathSymbol{\upiota}{\mathord}{txfontsA}{"13}
\DeclareMathSymbol{\upkappa}{\mathord}{txfontsA}{"14}
\DeclareMathSymbol{\uplambda}{\mathord}{txfontsA}{"15}
\DeclareMathSymbol{\upmu}{\mathord}{txfontsA}{"16}
\DeclareMathSymbol{\upnu}{\mathord}{txfontsA}{"17}
\DeclareMathSymbol{\upxi}{\mathord}{txfontsA}{"18}
\DeclareMathSymbol{\uppi}{\mathord}{txfontsA}{"19}
\DeclareMathSymbol{\uprho}{\mathord}{txfontsA}{"1A}
\DeclareMathSymbol{\upsigma}{\mathord}{txfontsA}{"1B}
\DeclareMathSymbol{\uptau}{\mathord}{txfontsA}{"1C}
\DeclareMathSymbol{\upupsilon}{\mathord}{txfontsA}{"1D}
\DeclareMathSymbol{\upphi}{\mathord}{txfontsA}{"1E}
\DeclareMathSymbol{\upchi}{\mathord}{txfontsA}{"1F}
\DeclareMathSymbol{\uppsi}{\mathord}{txfontsA}{"20}
\DeclareMathSymbol{\upomega}{\mathord}{txfontsA}{"21}
\DeclareMathSymbol{\upvarepsilon}{\mathord}{txfontsA}{"22}
\DeclareMathSymbol{\upvartheta}{\mathord}{txfontsA}{"23}
\DeclareMathSymbol{\upvarpi}{\mathord}{txfontsA}{"24}
\DeclareMathSymbol{\upvarrho}{\mathord}{txfontsA}{"25}
\DeclareMathSymbol{\upvarsigma}{\mathord}{txfontsA}{"26}
\DeclareMathSymbol{\upvarphi}{\mathord}{txfontsA}{"27}

\DeclareSymbolFont{ugmL}{OMX}{mdugm}{m}{n}
\SetSymbolFont{ugmL}{bold}{OMX}{mdugm}{b}{n}
\DeclareMathAccent{\wideparen}{\mathord}{ugmL}{"F3}
\def\pt{\partial}

\def\ra{\rightarrow}

\def\s{\subseteq}

\def\ol{\overline}

\def\vp{\varphi}

\def\es{\emptyset}

\def\mf{\mathfrak}

\def\pt{\partial}

\def\Om{\Omega}
\def\la{\lambda}
\def\al{\alpha}
\def\be{\beta}
\def\de{\delta}
\def\ga{\gamma}

\def\si{\sigma}

\def\Ga{\Gamma}
\def\La{\Lambda}

\def\ts{\times}
\def\ka{\kappa}

\def\iy{\infty}

\def\f{\frac}

\def\Span{{\rm{span}}}

\def\df{\mathrm d}
\def\im{\mathrm i}

\def\wh{\widehat}

\def\hra{\hookrightarrow}

\def\mcH{\mathcal{H}}

\def\mcL{\mathcal{L}}

\def\mcB{{\mathcal{B}}}

\def\mcA{\mathcal{A}}

\def\mcR{\mathcal{R}}

\def\mcE{\mathcal{E}}

	\DeclareMathOperator{\Div}{div}

	\DeclareMathOperator{\Real}{Re}

	\DeclareMathOperator{\dist}{dist}

	\DeclareMathOperator{\supp}{{supp}}

	\newcommand{\R}{\mathbb R}
	\newcommand{\N}{\mathbb N}

\begin{document} 
	
	%2017.06.05
	
\title{Optimal logarithmic stabilization for a weakly degenerate wave equation with boundary feedback}

\author{ 	Dong-Hui Yang 
	\thanks{ School of Mathematics and Statistics, Central South University, Changsha 410075, P.R. China, donghyang@outlook.com}~~~
	Mengze Gu
	\thanks{The corresponding author: School of Mathematics and Science, Changsha Normal University, Changsha 410083, China, gu3059268737@gmail.com}~~~
	Ghadir Shokor
	\thanks{School of Mathematics and Statistics, Beijing Institute of Technology, Beijing 100081, P.R. China, ghadirshokor1@gmail.com}~~~
	Yuanzhi Zhou
	\thanks{ School of Mathematics and Statistics, Central South University, Changsha 410075, P.R. China, 262111122@csu.edu.cn}}
	
	\date{}
	\maketitle{}
	\thispagestyle{empty}

\begin{abstract}
This paper studies the boundary feedback stabilization of a degenerate wave equation on the unit square with velocity damping on the top boundary. Using weighted Sobolev spaces and the Lumer--Phillips theorem, we establish the generation of a contraction $C_0$-semigroup and obtain	a modal decomposition. Through resolvent analysis and the Batty--Duyckaerts theorem, we prove strong stability and establish a logarithmic energy decay estimate of order $[\log(2+t)]^{-(2-\alpha)}$ for initial data in the domain of the generator. We construct quasimodes to show that this rate is optimal.
	
	
	\medskip
	
\end{abstract}
	
\section{Introduction}
The boundary stabilization of wave equations and the asymptotic behavior of dissipative $C_0$-semigroups $S(t)=e^{t\mf{A}}$ on a Hilbert space $\mcH$ constitute a classical and central theme in control theory of partial differential equations; see, for instance, the references \cite{Komornik, Lions, Pazy, Weiss, Zuazua}. Early foundational works established exponential energy decay for wave equations subject to boundary velocity feedback via multiplier techniques and semigroup methods, including the ``controllability implies stabilizability'' principle of Russell \cite{Russell} and the boundary stabilization results of Chen \cite{Chen, Chen1}, Lasiecka and Triggiani \cite{Lasiecka, Lasiecka1, Triggiani}, and Yao \cite{Yao} (see also \cite{Coron} for nonlinear extensions). A decisive geometric characterization was obtained by Bardos, Lebeau, and Rauch \cite{Bardos}, who proved that uniform exponential stabilization holds if and only if the damped region satisfies the Geometric Control Condition (GCC) (up to boundary diffractive effects). In the abstract semigroup framework \cite{Pazy, Weiss}, such uniform exponential decay is equivalently characterized by the Gearhart-Pr\"uss theorem \cite{Gearhart, Pruss} through the uniform boundedness of the resolvent $(\im\la - \mf{A})^{-1}$ along the imaginary axis $\im\R$. For a broader overview of the controllability and stabilization of partial differential equations, we refer the reader to \cite{Alabau, Bardos, Chen, Chen1, Coron, Fragnelli, Fursikov, Komornik, Lasiecka, Lasiecka1, Lions, Privat, Rousseau, Russell, Triggiani, Weiss, Yang9, Yang, Yang3, Yang5, Yang2, Yao, Zuazua} (see also \cite{Guo, Yang8} for related shape design problems).

When the GCC fails or when degeneracy prevents uniform observability \cite{Privat}, uniform exponential stability in the energy space generally breaks down, and one investigates strong stability as well as quantitative non-uniform decay rates for smoother initial data in $D(\mf{A})$.  A classical sufficient criterion for strong stability is provided by the Arendt-Batty-Lyubich-V\~u theorem \cite{Arendt,Lyubich}. A bounded $C_0$-semigroup is strongly stable if the spectrum of its generator on the imaginary axis is at most countable and the adjoint generator has no eigenvalues there. To quantify slow decay when the resolvent grows exponentially along $\im\R$, Lebeau \cite{Lebeau} and Lebeau-Robbiano \cite{LebeauRobbiano} (see also \cite{Rousseau}) pioneered the use of elliptic Carleman estimates to establish logarithmic energy decay rates of order $[\log(2+t)]^{-2}$ without geometric conditions.  Batty and Duyckaerts \cite{Batty} quantified the relationship between resolvent growth and non-uniform semigroup decay on Banach spaces. In particular, a resolvent bound of the form $\exp(C|\lambda|^\gamma)$, with $\gamma>0$, gives a logarithmic energy decay estimate of order $[\log(2+t)]^{-2/\gamma}$ for initial data in $D(\mf{A})$. In the polynomial regime, Borichev and Tomilov \cite{Borichev} obtained a sharp characterization on Hilbert spaces.

In recent years, significant progress has been made on the controllability and stabilization of degenerate and sub-elliptic wave equations, where degeneracies in the principal part or near the boundary alter the propagation of singularities and spectral asymptotics; see, for example, Alabau-Boussouira, Cannarsa, and Leugering \cite{Alabau}, Fragnelli and Mugnai \cite{Fragnelli}, and Yang et al. \cite{Yang3, Yang2} (as well as \cite{Guo, Yang8} for related degenerate boundary problems). In particular, for damped waves associated with hypoelliptic or Grushin-type operators, Laurent and L\'eautaud \cite{Laurent} established sharp parameter-dependent logarithmic decay rates by combining resolvent bounds with localized quasimode constructions. Motivated by these developments, the present work addresses the boundary feedback stabilization of a wave equation with boundary degeneracy $x_2^\al$, showing that the interplay between the degenerate boundary layer and the damping at the non-degenerate boundary induces a resolvent growth of order $\exp(C|\la|^{\f{2}{2-\al}})$ and yields the optimal logarithmic energy decay rate $[\log(2+t)]^{-(2-\al)}$ in Theorem~\ref{12.05.T1}.

In this paper, we consider the following degenerate damped wave equation:
\begin{equation}\label{12.03.1}
	\begin{cases}
		\partial_{tt}\varphi - \operatorname{div}(x_2^\al\nabla\varphi) = 0,
		&\text{in } \Omega\times(0,+\infty),\\
		\varphi = 0,
		&\text{on } \Gamma\times(0,+\infty),\\
		\frac{\partial\varphi}{\partial\nu_w} = -\partial_t\varphi, 
		&\text{on } \Gamma_2^1 \times (0,+\infty),\\
		\varphi(0) = \varphi^0,  \partial_t\varphi(0) = \varphi^1,
		&\text{in } \Omega,
	\end{cases}
\end{equation}
where $\Omega = (0,1)^2$ and $\alpha \in (0,1)$. Here, the boundary segments and the degenerate weight function are given by
\begin{equation*}
	\Gamma_1^i = \{i\}\times (0,1) \text{ and } \Gamma_2^i = (0,1)\times \{i\} \text{ for } i=0,1, \quad \Gamma = \partial\Omega - \Gamma_2^1, \quad w(x_2) = x_2^\al.
\end{equation*}
Moreover, $\frac{\partial\varphi}{\partial\nu_w} = w\nabla \varphi\cdot\nu = \partial_{x_2}\varphi$ denotes the weighted outward normal derivative on $\Gamma_2^1\times (0,+\infty)$ (since $w=1$ and the unit outward normal is $\nu=(0,1)$ on $\Gamma_2^1$), $(\varphi^0, \varphi^1) \in H_\Gamma^1(\Omega;w) \times L^2(\Omega)$ are the initial data (with the weighted Sobolev space $H_\Gamma^1(\Omega;w)$ to be defined in Section~\ref{S2}), and $\mathcal{A}\varphi := -\operatorname{div}(w\nabla\varphi)$ denotes the associated degenerate elliptic operator.

The dependence on the degeneracy parameter is explicit in the decay exponent. For each fixed $0<\alpha<1$ the sharp energy scale in Theorem \ref{12.05.T1} is $[\log(2+t)]^{-(2-\alpha)}$. Thus $\alpha$ enters the power of the logarithm. The direction of degeneracy also matters. On the same square with the same Dirichlet conditions and top boundary velocity feedback the anisotropic matrix $A_{\mathrm{an}}=\operatorname{diag}(1,x_2^\alpha)$ admits polynomial energy decay for initial data in the domain of its generator with respect to its natural energy norm. In the present model $A=x_2^\alpha I_2$ the tangential coefficient also degenerates. This produces modes localized near $x_2=0$ and leads to the optimal logarithmic stabilization established below.

The main contributions of this paper are the completeness of the separated-variable eigenfunction system in the weighted energy space (Lemma~\ref{12.04.L4}) and the optimal logarithmic stability and strong stability of \eqref{12.03.1} (Theorem~\ref{12.05.T1}).

The remainder of the paper is organized as follows. In Section~\ref{S2}, we present the functional setting in weighted Sobolev spaces, establish the generation of a contraction semigroup (and hence the existence of mild solutions) for \eqref{12.03.1}, and reduce the spectral analysis to a family of one-dimensional problems by separation of variables. Section~\ref{S3} is devoted to proving the resolvent estimate, constructing localized quasimodes near the degenerate boundary, and completing the proof of Theorem~\ref{12.05.T1}.

\section{Preliminaries}\label{S2}

In this section, we present the functional setting in weighted Sobolev spaces, establish the generation of a contraction semigroup (and hence the existence of mild solutions) for \eqref{12.03.1}, and carry out the modal decomposition and completeness analysis via the method of separation of variables.

\subsection{Weighted Sobolev spaces}\label{S2.1}

Define 
\begin{equation*}
	\wh H^1(\Om; w)=\left\{ u\in L^2(\Om)\colon w|\nabla u|^2\in L^1(\Om) \right\}, 
\end{equation*}
where $\nabla u=(\pt_{x_1}u,\pt_{x_2}u)$ is the distributional gradient. Its inner product and norm are defined by 
\begin{equation*}
	(u,v)_{\wh H^1(\Om;w)}=\int_\Om \left(uv+w\nabla u\cdot \nabla v\right)\df x,\quad \|u\|_{\wh H^1(\Om;w)}=(u,u)_{\wh H^1(\Om;w)}^\f{1}{2}. 
\end{equation*}
Define
\begin{equation*}
	H^1(\Om;w)=\text{the closure of $C^\iy(\ol \Om)$ in } \wh H^1(\Om;w). 
\end{equation*}

For subsets $X$ and $Y$ of a Euclidean space, set
\[
\dist(X,Y)=\inf\{|x-y|:x\in X,\ y\in Y\},
\]
with the convention $\inf\varnothing=+\infty$. Define
\begin{equation*}
	C_\Ga^\iy(\ol\Om)=\left\{u\in C^\iy(\ol\Om)\colon \text{there exists } \de=\de(u)>0 \text{ such that } \dist(\supp u, \Ga)>\de\right\}. 
\end{equation*}
Define 
\begin{equation*}
	H_\Ga^1(\Om;w)=\text{the closure of $C_\Ga^\iy(\ol\Om)$ in } H^1(\Om;w), 
\end{equation*}
and let $H_\Ga^{-1}(\Om;w)$ denote the dual space of $H_\Ga^1(\Om;w)$ with respect to the pivot space $L^2(\Om)$. 

\begin{lemma}\label{12.03.L1}
	Let $\al\in (0,1)$. Then 
	\begin{equation}\label{12.03.2}
		\int_\Om x_2^{\al-2} u^2\df x\leq \f{4}{(1-\al)^2}\int_\Om x_2^\al (\pt_{x_2}u)^2\df x, \text{ for all } u\in H_\Ga^1(\Om;w). 
	\end{equation}
\end{lemma}

\begin{proof}
We first prove \eqref{12.03.2} for $u\in C_\Ga^\iy(\ol\Om)$. Fix $\be\in(\al,1)$. Since $u(x_1,0)=0$ for every $x_1\in(0,1)$, the Cauchy-Schwarz inequality yields
	\begin{equation*}
		\begin{split}
			u^2(x_1,x_2)
			&=|u(x_1,x_2)-u(x_1,0)|^2=\left(\int_0^{x_2} \pt_{x_2} u(x_1,s)\df s\right)^2\\
			&\leq \left(\int_0^{x_2}s^{\be}|\pt_{x_2}u(x_1,s)|^2\df s\right)\left(\int_0^{x_2}s^{-\be}\df s\right)=\f{1}{1-\be}x_2^{1-\be}\int_0^{x_2}s^\be |\pt_{x_2}u(x_1,s)|^2\df s. 
		\end{split}
	\end{equation*}
	Multiplying both sides by $x_2^{\al-2}$, integrating over $\Om=(0,1)^2$, and using Fubini's theorem, we obtain 
	\begin{equation*}
		\begin{split}
			\int_\Om x_2^{\al-2}u^2\df x
			&\leq \f{1}{1-\be}\int_0^1\int_0^1 x_2^{\al-\be-1}\int_0^{x_2}s^\be |\pt_{x_2}u(x_1,s)|^2\df s\df x_2\df x_1\\
			&=\f{1}{1-\be}\int_0^1 \int_0^1\left(\int_{s}^1 x_2^{\al-\be-1}\df x_2\right)s^\be |\pt_{x_2}u(x_1,s)|^2\df s\df x_1\\
			&\leq \f{1}{(1-\be)(\be-\al)}\int_0^1\int_0^1 s^\al |\pt_{x_2}u(x_1,s)|^2\df s\df x_1, 
		\end{split}
	\end{equation*}
	where we used $\int_s^1 x_2^{\al-\be-1}\df x_2 = \f{s^{\al-\be}-1}{\be-\al} \leq \f{s^{\al-\be}}{\be-\al}$ since $\be > \al$. Taking $\be=\f{\al+1}{2}$, we deduce \eqref{12.03.2} for all $u\in C_\Ga^\iy(\ol\Om)$. 
	
	Finally, for any $u\in H_\Ga^1(\Om;w)$, there exists a sequence $\{u_k\}_{k=1}^\iy \s  C_\Ga^\iy(\ol\Om)$ converging to $u$ in $H_\Ga^1(\Om;w)$ (and hence almost everywhere in $\Om$ up to a subsequence). Applying \eqref{12.03.2} to $u_k$ and passing to the limit via Fatou's lemma yields \eqref{12.03.2} for $u\in H_\Ga^1(\Om;w)$. This completes the proof. 
\end{proof}

\begin{remark}\label{12.03.R1}
	From \eqref{12.03.2} and the fact that $1\leq x_2^{\al-2}$ for all $x_2\in (0,1)$, we immediately obtain 
	\begin{equation}\label{12.03.3}
		\int_\Om u^2\df x\leq \f{4}{(1-\al)^2}\int_\Om x_2^\al (\pt_{x_2}u)^2\df x\leq \f{4}{(1-\al)^2}\int_\Om w|\nabla u|^2\df x, \text{ for all } u\in H_\Ga^1(\Om;w), 
	\end{equation}
	which is the weighted Poincar\'e inequality in $H_\Ga^1(\Om;w)$. Throughout this paper, we equip $H_\Ga^1(\Om;w)$ with the equivalent norm 
	\begin{equation*}
		\|u\|_{H_\Ga^1(\Om;w)}=\left(\int_\Om w|\nabla u|^2\df x\right)^\f{1}{2},
	\end{equation*}
	and denote its associated inner product by $(u,v)_{H_\Ga^1(\Om;w)} = \int_\Om w\nabla u\cdot \nabla v\df x$. 
\end{remark}

\begin{lemma}[\cite{Yang,Yang8}]\label{12.03.L2}
	The embedding $H_\Ga^1(\Om;w)\hra L^2(\Om)$ is compact. 
\end{lemma}

Consider the unbounded elliptic operator $\mcA u := -\Div(w\nabla u)$ with domain
\begin{equation*}
	D(\mcA) := \left\{u \in H_\Ga^1(\Om;w) \colon \mcA u\in L^2(\Om) \text{ and } \f{\pt u}{\pt\nu_w} = 0 \text{ on } \Ga_2^1\right\},
\end{equation*}
where the boundary condition is understood in the weak sense, i.e., 
\begin{equation*}
	\int_\Om w\nabla u\cdot\nabla v\df x = \int_\Om (\mcA u)v\df x, \mbox{ for all }v\in H_\Ga^1(\Om;w).
\end{equation*} 
By the Lax-Milgram theorem and the compact embedding $H_\Ga^1(\Om;w)\hra L^2(\Om)$ established in Lemma~\ref{12.03.L2}, $\mcA$ is a positive, self-adjoint operator on $L^2(\Om)$ with a compact inverse $\mcA^{-1}: L^2(\Om) \ra L^2(\Om)$. Consequently, $\mcA$ admits a discrete sequence of positive eigenvalues
\begin{equation*}
	0 < \la_1 \leq \la_2 \leq \la_3 \leq \cdots, \quad \la_n \ra +\iy \text{ as } n \ra \iy,
\end{equation*}
where, by the weighted Poincar\'e inequality \eqref{12.03.3}, the principal eigenvalue satisfies $\la_1 \geq \f{(1-\al)^2}{4}$. Furthermore, we denote by $\{\Phi_n\}_{n\in\N^*}$ a corresponding orthonormal basis of $L^2(\Om)$ composed of eigenfunctions of $\mcA$, i.e., $\mcA \Phi_n = \la_n \Phi_n$ for all $n\in\N^*$.

\begin{lemma}\label{12.04.L1}
	Let $\al\in (0,1)$. There exists a unique bounded linear trace operator 
	\begin{equation*}
		T: H_\Ga^1(\Om;w) \ra L^2(\Ga_2^1)
	\end{equation*}
	such that $Tu = u|_{\Ga_2^1}$ for all $u \in C_\Ga^\iy(\ol\Om)$. Moreover, $T: H_\Ga^1(\Om;w) \ra L^2(\Ga_2^1)$ is compact, and there exists a constant $C>0$ depending only on $\al$ such that 
	\begin{equation}\label{12.04.1}
		\|Tu\|_{L^2(\Ga_2^1)} \leq C \|u\|_{H_\Ga^1(\Om;w)},  \text{ for all } u\in H_\Ga^1(\Om;w).
	\end{equation}
\end{lemma}

\begin{proof}
	Consider the upper half-subdomain $\Om_+ := (0,1) \times \left(\f{1}{2}, 1\right) \subset \Om$. Since $x_2^\al \geq 2^{-\al} > 0$ for all $(x_1,x_2)\in \Om_+$, the restriction $u|_{\Om_+}$ of any $u\in H_\Ga^1(\Om;w)$ belongs to the classical Sobolev space $H^1(\Om_+)$ with 
	\begin{equation*}
		\|u\|_{H^1(\Om_+)}^2 = \int_{\Om_+} \left(|u|^2 + |\pt_{x_1}u|^2 + |\pt_{x_2}u|^2\right)\df x \leq C_\al \|u\|_{H_\Ga^1(\Om;w)}^2,
	\end{equation*}
	where we used \eqref{12.03.3} and $C_\al = \f{4}{(1-\al)^2} + 2^\al$. Since $\Ga_2^1 = (0,1)\times\{1\}$ is a flat portion of $\pt\Om_+$, the classical Sobolev trace theorem on $H^1(\Om_+)$ guarantees that the restriction map $u \mapsto u|_{\Ga_2^1}$ extends uniquely to a bounded and compact linear operator $T: H_\Ga^1(\Om;w) \ra L^2(\Ga_2^1)$ satisfying \eqref{12.04.1}. This completes the proof. 
\end{proof}

\subsection{Mild solution}\label{S2.2} 

Define the energy Hilbert space 
\begin{equation*}
	\mcH = H_\Ga^1(\Om;w) \ts L^2(\Om)
\end{equation*}
equipped with the inner product and norm
\begin{equation*}
	\left( U,V \right)_{\mcH} = \int_\Om w\nabla u_1 \cdot \nabla v_1\df x + \int_\Om u_2 v_2\df x,\quad \left\|U\right\|_{\mcH} =(U,U)_\mcH^\f{1}{2}
\end{equation*}
for all $U=(u_1,u_2),\, V=(v_1,v_2)\in \mcH$. 

We rewrite system \eqref{12.03.1} as a first-order abstract Cauchy problem in $\mcH$:
\begin{equation}\label{12.04.2}
	\begin{cases}
		\f{\df \Phi(t)}{\df t} = \mf{A} \Phi(t), &\text{for } t > 0,\\
		\Phi(0) = \Phi^0,
	\end{cases}
\end{equation}
where $\Phi(t) = (\vp(\cdot,t), \pt_t\vp(\cdot,t))$ and $\Phi^0 := (\vp^0, \vp^1)$, and the unbounded linear operator 
\begin{equation*}
	\mf{A}: D(\mf{A}) \s  \mcH \ra \mcH
\end{equation*}
is defined by
\begin{equation}\label{12.04.3}
	\mf{A} U= \left(v, \, \Div(w\nabla u)\right),  \text{ for } U=(u,v)\in D(\mf{A})
\end{equation}
with domain
\begin{equation}\label{12.04.4}
	D(\mf{A}) = \left\{(u,v) \in \left[H_\Ga^1(\Om;w) \right]^2 \colon \Div(w\nabla u) \in L^2(\Om) \text{ and } \f{\pt u}{\pt\nu_w} = -v \text{ on } \Ga_2^1 \right\}.
\end{equation}
Here, the normal derivative $\f{\pt u}{\pt\nu_w} = w\nabla u\cdot\nu = \pt_{x_2}u|_{\Ga_2^1}$ on $\Ga_2^1 = (0,1)\ts\{1\}$ is understood in the weak (variational) sense via Green's formula:
\begin{equation}\label{12.04.5}
	\int_\Om \Div(w\nabla u)\psi\df x + \int_\Om w\nabla u \cdot \nabla \psi\df x = \int_{\Ga_2^1} \f{\pt u}{\pt\nu_w}\psi\df x_1,  \text{ for all } \psi \in H_\Ga^1(\Om;w).
\end{equation}

\begin{lemma}\label{12.04.L2}
	Let $\al\in (0,1)$. The operator $\mf{A}$ defined in \eqref{12.04.3}-\eqref{12.04.5} is maximally dissipative and generates a $C_0$-semigroup of contractions $\{S(t)\}_{t\geq 0}$ on $\mcH$. Consequently, for every initial datum $\Phi^0 = (\vp^0, \vp^1) \in \mcH$, the Cauchy problem \eqref{12.04.2} admits a unique mild solution 
	\begin{equation*}
		\Phi(t) = S(t)\Phi^0 \in C([0,+\iy); \mcH).
	\end{equation*}
	Moreover, if $\Phi^0 \in D(\mf{A})$, then $\Phi(t)$ is a classical solution satisfying
	\begin{equation*}
		\Phi \in C^1([0,+\iy); \mcH) \cap C([0,+\iy); D(\mf{A})),
	\end{equation*}
	and the energy $E(t) := \f{1}{2}\|\Phi(t)\|_{\mcH}^2$ satisfies the dissipation identity
	\begin{equation}\label{12.04.6}
		\f{\df}{\df t}E(t) = -\|\pt_t\vp(\cdot,t)\|_{L^2(\Ga_2^1)}^2 \leq 0,  \text{ for all } t \geq 0.
	\end{equation}
\end{lemma}

\begin{proof}
We apply the Lumer-Phillips theorem (see \cite[Chapter~1, Theorem 4.3]{Pazy}, or \cite[Theorem 7.4, p.~185]{Brezis}) to show that $\mf{A}$ generates a $C_0$-semigroup of contractions on $\mcH$.
	
	\textit{Step 1}. Dissipativity.
	
	For any $U = (u,v) \in D(\mf{A})$, using \eqref{12.04.3} and applying Green's formula \eqref{12.04.5} with $\psi=v$ together with the boundary condition $\f{\pt u}{\pt\nu_w} = -v$ on $\Ga_2^1$, we compute
	\begin{equation*}
		(\mf{A} U, U)_{\mcH} 
		= \int_\Om w\nabla v \cdot \nabla u\df x + \int_\Om \left[\Div(w\nabla u)\right]v\df x = \int_{\Ga_2^1} \f{\pt u}{\pt\nu_w}v\df x_1 = -\|v\|_{L^2(\Ga_2^1)}^2 \leq 0.
	\end{equation*}
	Hence, $\mf{A}$ is dissipative.
	
	\textit{Step 2}. Maximality (range condition $\mcR(I - \mf{A}) = \mcH$).
	
	Given any $F = (f_1, f_2) \in \mcH$, we seek $U = (u,v) \in D(\mf{A})$ such that $(I - \mf{A})U = F$, which is equivalent to
	\begin{equation}\label{12.04.7}
		v = u - f_1 \in H_\Ga^1(\Om;w)  \text{ and }  u - \Div(w\nabla u) = f_1 + f_2.
	\end{equation}
	To solve for $u \in H_\Ga^1(\Om;w)$, consider the bilinear form $a: H_\Ga^1(\Om;w) \ts H_\Ga^1(\Om;w) \ra \mathbb{R}$ defined by
	\begin{equation*}
		a(u,\psi) = \int_\Om u\psi\df x + \int_\Om w\nabla u \cdot \nabla \psi\df x + \int_{\Ga_2^1} u\psi\df x_1,
	\end{equation*}
	and the linear functional $\ell: H_\Ga^1(\Om;w) \ra \mathbb{R}$ given by
	\begin{equation*}
		\ell(\psi) := \int_\Om (f_1 + f_2)\psi\df x + \int_{\Ga_2^1} f_1\,\psi\df x_1.
	\end{equation*}
	By the Cauchy-Schwarz inequality, Remark~\ref{12.03.R1}, and Lemma~\ref{12.04.L1}, $a(\cdot,\cdot)$ is continuous and coercive on $H_\Ga^1(\Om;w)$ (since $a(u,u) \geq \|u\|_{H_\Ga^1(\Om;w)}^2$), and $\ell$ is bounded on $H_\Ga^1(\Om;w)$. By the Lax-Milgram theorem, there exists a unique $u \in H_\Ga^1(\Om;w)$ such that 
	\begin{equation}\label{12.04.8}
		a(u,\psi) = \ell(\psi),  \text{ for all } \psi \in H_\Ga^1(\Om;w).
	\end{equation}
	Choosing test functions $\psi \in C_0^\iy(\Om)$ in \eqref{12.04.8}, we obtain in the sense of distributions that
	\begin{equation*}
		\Div(w\nabla u) = u - f_1 - f_2 \in L^2(\Om).
	\end{equation*}
	Substituting this back into \eqref{12.04.8} and comparing with Green's formula \eqref{12.04.5}, we deduce that
	\begin{equation*}
		\int_{\Ga_2^1} \f{\pt u}{\pt\nu_w}\psi\df x_1 = -\int_{\Ga_2^1} (u - f_1)\psi\df x_1 = -\int_{\Ga_2^1} v \psi\df x_1, \text{ for all } \psi \in H_\Ga^1(\Om;w).
	\end{equation*}
	Since the trace map $T: H_\Ga^1(\Om;w) \ra L^2(\Ga_2^1)$ has dense range (as $C_0^\iy(\Ga_2^1) \s  T(C_\Ga^\iy(\ol\Om))$), it follows that $\f{\pt u}{\pt\nu_w} = -v$ in $L^2(\Ga_2^1)$. Since $v = u - f_1 \in H_\Ga^1(\Om;w)$, we see that $U = (u,v) \in D(\mf{A})$ satisfies $(I-\mf{A})U = F$.
	
	Finally, by the Lumer-Phillips theorem (see \cite[Theorem 4.3, p.~14]{Pazy} or \cite[Theorem 7.4, p.~185]{Brezis}), noting that $D(\mf{A})$ is automatically dense in $\mcH$ since $\mcH$ is a Hilbert space and $\mf{A}$ is $m$-dissipative, $\mf{A}$ generates a $C_0$-semigroup of contractions $\{S(t)\}_{t\geq 0}$ on $\mcH$. The existence and uniqueness of mild and classical solutions, as well as the energy identity \eqref{12.04.6}, follow directly from standard semigroup theory. This completes the proof.
\end{proof}

\subsection{Method of separation of variables}\label{S2.3}
Set $\La=(0,1)$ and $\La_T=\La\ts (0,T)$, and recall that $w(x_2)=x_2^\al$ for $x_2\in\La$ with $\al\in (0,1)$. We define the one-dimensional elliptic operators
\begin{equation*}
	\mcA^{(1)}u = -\pt_{x_1x_1}u  \text{ in }\La, \quad \mcA_0^{(2)}u = -\pt_{x_2}(w\pt_{x_2}u)  \text{ in }\La, 
\end{equation*}
so that the two-dimensional elliptic operator $\mcA u = -\Div(w\nabla u)$ formally decomposes as
\begin{equation}\label{12.05.1}
	\mcA u = w\mcA^{(1)}u + \mcA_0^{(2)}u  \text{ in }\Om. 
\end{equation}

Define the one-dimensional weighted Sobolev space
\begin{equation*}
	\wh H^1(\La;w) = \left\{u\in L^2(\La)\colon w(\pt_{x_2}u)^2\in L^1(\La)\right\}, 
\end{equation*}
equipped with the inner product and norm
\begin{equation*}
	(u,v)_{\wh H^1(\La;w)} = \int_\La \left(uv + w\pt_{x_2}u\,\pt_{x_2}v\right)\df x_2, \quad \|u\|_{\wh H^1(\La;w)} = (u,u)_{\wh H^1(\La;w)}^\f{1}{2}. 
\end{equation*}
Define 
\begin{equation*}
	H^1(\La;w) = \text{the closure of $C^\iy(\ol\La)$ in } \wh H^1(\La;w). 
\end{equation*}
To incorporate the Dirichlet boundary condition at the degenerate endpoint $x_2=0$ while leaving $x_2=1$ free, we set
\begin{equation*}
	C_{\{0\}}^\iy(\ol\La)= \left\{u\in C^\iy(\ol\La)\colon \dist(\supp u, \{0\})>0\right\}, 
\end{equation*}
and define
\begin{equation*}
	V_\al\equiv H_{\{0\}}^1(\La;w)  = \text{the closure of $C_{\{0\}}^\iy(\ol\La)$ in } H^1(\La;w). 
\end{equation*}
Let $V_\al^{-1}\equiv H_{\{0\}}^{-1}(\La;w)$ denote the dual space of $V_\al$ with respect to the pivot space $L^2(\La)$. 

Furthermore, define
\begin{equation*}
	H^2(\La;w) = \left\{u\in H^1(\La;w)\colon \mcA_0^{(2)}u\in L^2(\La)\right\}, 
\end{equation*}
with the inner product and norm
\begin{equation*}
	(u,v)_{H^2(\La;w)} = (u,v)_{H^1(\La;w)} + (\mcA_0^{(2)}u, \mcA_0^{(2)}v)_{L^2(\La)}, \quad \|u\|_{H^2(\La;w)} = (u,u)_{H^2(\La;w)}^\f{1}{2}. 
\end{equation*}
Since $w(x_2)$ is strictly positive away from $x_2=0$, any $u\in H^2(\La;w)$ belongs to $H^2(\f{1}{2},1)\hookrightarrow C^1([\f{1}{2},1])$, so the trace $\pt_{x_2}u(1)$ is well-defined. The domain of $\mcA_0^{(2)}$ (with the Neumann boundary condition at $x_2=1$) is given by
\begin{equation*}
	D(\mcA_0^{(2)}) = \left\{u\in V_\al\cap H^2(\La;w)\colon \pt_{x_2}u(1)=0\right\}.
\end{equation*}

\begin{remark}\label{12.04.R1}
	The analogues of Lemmas~\ref{12.03.L1} and \ref{12.03.L2} as well as Remark~\ref{12.03.R1} also hold for $V_\al$. Moreover, throughout this paper, we equip $V_\al$ with the equivalent norm
	\begin{equation*}
		\|u\|_{V_\al}=\left(\int_\La w (\pt_{x_2}u)^2\df x_2\right)^\f{1}{2}
	\end{equation*}
	and denote its associated inner product by $(u,v)_{V_\al}=\int_\La w(\pt_{x_2}u)(\pt_{x_2}v)\df x_2$. 
\end{remark}

From Remark~\ref{12.04.R1}, the operator $\mcA_0^{(2)}$ admits a discrete point spectrum
\begin{equation*}
	0<\la_{01}^{(2)}\leq \la_{02}^{(2)}\leq \la_{03}^{(2)}\leq \cdots, \quad \la_{0n}^{(2)}\ra +\iy \text{ as }n\ra\iy.  
\end{equation*}
Moreover, $\la_{01}^{(2)} \geq \f{(1-\al)^2}{4}$. We denote by $\{Y_{0n}\}_{n\in\N^*}$ an orthonormal basis of $L^2(\La)$ consisting of the corresponding eigenfunctions, i.e., $\mcA_0^{(2)}Y_{0n}=\la_{0n}^{(2)} Y_{0n}$ for all $n\in\N^*$.

Denote 
\begin{equation*}
	X_m(x_1) = \sqrt{2}\sin(m\pi x_1), \text{ and } \la_m^{(1)} = m^2\pi^2 \text{ for all } m\in\N^*. 
\end{equation*}
It is well known that $\{X_m\}_{m\in\N^*}$ forms a complete orthonormal basis of $L^2(\La)$ consisting of eigenfunctions of the Dirichlet Laplacian $\mcA^{(1)}$ on $\La=(0,1)$, namely,
\begin{equation*}
	\mcA^{(1)} X_m = \la_m^{(1)} X_m  \text{ in }\La, \quad X_m(0) = X_m(1) = 0.
\end{equation*}

Since $\{X_m\}_{m\in\N^*}$ forms a complete orthonormal basis of $L^2(\La)$, every $u\in L^2(\Om)$ admits the orthogonal expansion
\begin{equation*}
	u(x_1,x_2) = \sum_{m=1}^\iy u_m(x_2)X_m(x_1)  \text{ in } L^2(\Om),
\end{equation*}
where the Fourier coefficients are given by
\begin{equation*}
	u_m(x_2) := \int_\La u(x_1,x_2)X_m(x_1)\df x_1 \in L^2(\La),  \text{ for } m\in\N^*,
\end{equation*}
and satisfy Parseval's identity $\|u\|_{L^2(\Om)}^2 = \sum_{m=1}^\iy \|u_m\|_{L^2(\La)}^2$. Moreover, for each $u\in D(\mcA)$, we have $u_m \in D(\mcA_0^{(2)})$ for all $m\in\N^*$, and
\begin{equation*}
	\mcA u = \sum_{m=1}^\iy \left(\mcA_0^{(2)}u_m + \la_m^{(1)} w u_m\right)X_m(x_1)  \text{ in } L^2(\Om). 
\end{equation*}
Hence, for each $m\in\N^*$, we can define the one-dimensional operator
\begin{equation}\label{12.05.3}
	\mcA_m^{(2)}v := \mcA_0^{(2)}v + \la_m^{(1)} w v,  \text{ for } v \in D(\mcA_m^{(2)}) := D(\mcA_0^{(2)}).
\end{equation}

From \eqref{12.05.3} and Remark~\ref{12.04.R1}, for each fixed $m\in\N^*$, the self-adjoint operator $\mcA_m^{(2)}$ admits a discrete point spectrum
\begin{equation*}
	0<\la_{m1}^{(2)}\leq \la_{m2}^{(2)}\leq \la_{m3}^{(2)}\leq \cdots, \quad \la_{mn}^{(2)}\ra +\iy  \text{ as } n\ra\iy. 
\end{equation*}
Moreover, by the Rayleigh quotient and the one-dimensional Hardy-Poincar\'e inequality, the principal eigenvalue satisfies $\la_{m1}^{(2)} \geq \la_{01}^{(2)} \geq \f{(1-\al)^2}{4}$. We denote by $\{Y_{mn}\}_{n\in\N^*}$ an orthonormal basis of $L^2(\La)$ consisting of the corresponding eigenfunctions, i.e., $\mcA_m^{(2)}Y_{mn}=\la_{mn}^{(2)}Y_{mn}$ for all $n\in\N^*$.

Denote 
\begin{equation*}
	\mcE=\Span\left\{X_m(x_1)Y_{mn}(x_2)\colon m,n\in\N^*\right\}. 
\end{equation*}
Then we obtain the following lemma. 

\begin{lemma}\label{12.04.L4}
	We have 
	\begin{equation*}
		H_\Ga^1(\Om;w)=\text{the closure of $\mcE$ in } H_\Ga^1(\Om;w). 
	\end{equation*}
\end{lemma}

\begin{proof}
	For each $m,n \in \N^*$, set $\psi_{mn}(x_1, x_2) := X_m(x_1)Y_{mn}(x_2)$. Since $X_m \in H_0^1(\La)$ with $\mcA^{(1)}X_m = \la_m^{(1)}X_m$ and $Y_{mn} \in D(\mcA_m^{(2)}) = D(\mcA_0^{(2)}) \s V_\al$ with $\mcA_m^{(2)}Y_{mn} = \la_{mn}^{(2)}Y_{mn}$ and $\pt_{x_2}Y_{mn}(1) = 0$, a standard approximation argument shows that $\psi_{mn} \in H_\Ga^1(\Om;w)$ (so $\mcE \s H_\Ga^1(\Om;w)$) and that $\psi_{mn}$ satisfies
	\begin{equation*}
		\mcA \psi_{mn} = w\mcA^{(1)}\psi_{mn} + \mcA_0^{(2)}\psi_{mn} = X_m \mcA_m^{(2)}Y_{mn} = \la_{mn}^{(2)} \psi_{mn} \text{ in } \Om, \quad \f{\pt \psi_{mn}}{\pt \nu_w} = 0 \text{ on } \Ga_2^1.
	\end{equation*}
	In particular, $\psi_{mn} \in D(\mcA)$ (with the homogeneous Neumann condition on $\Ga_2^1$), and integrating by parts yields
	\begin{equation}\label{12.05.4}
		\begin{split} 
		(u, \psi_{mn})_{H_\Ga^1(\Om;w)} 
		&= \int_\Om w\nabla u \cdot \nabla \psi_{mn}\df x \\
		&= \int_\Om u (\mcA\psi_{mn})\df x = \la_{mn}^{(2)} (u, \psi_{mn})_{L^2(\Om)},  \text{ for all } u \in H_\Ga^1(\Om;w).
		\end{split} 
	\end{equation}
	
	To prove that $\mcE$ is dense in the Hilbert space $H_\Ga^1(\Om;w)$, it suffices to show that $\mcE^\perp = \{0\}$. Let $u \in H_\Ga^1(\Om;w)$ satisfy $(u, \psi_{mn})_{H_\Ga^1(\Om;w)} = 0$ for all $m,n \in \N^*$. Since $\la_{mn}^{(2)} > 0$, it follows from \eqref{12.05.4} that $(u, \psi_{mn})_{L^2(\Om)} = 0$ for all $m,n \in \N^*$. Because $\{X_m\}_{m\in\N^*}$ is an orthonormal basis of $L^2(\La)$ and, for each fixed $m\in\N^*$, $\{Y_{mn}\}_{n\in\N^*}$ is an orthonormal basis of $L^2(\La)$, the family $\{\psi_{mn}\}_{m,n\in\N^*}$ forms a complete orthonormal basis of $L^2(\Om)$ (by Fubini's theorem and Parseval's identity). Consequently, $u = 0$ in $L^2(\Om)$, and thus $u = 0$ in $H_\Ga^1(\Om;w)$. This completes the proof.
\end{proof}

\begin{remark}\label{12.04.R2}
	As shown in the proof of Lemma~\ref{12.04.L4}, $\{\psi_{mn}\}_{m,n\in\N^*}$ forms a complete orthonormal basis of $L^2(\Om)$ consisting of eigenfunctions of the self-adjoint operator $\mcA$ (subject to $u=0$ on $\Ga$ and $\f{\pt u}{\pt\nu_w}=0$ on $\Ga_2^1$), and the spectrum of $\mcA$ is explicitly characterized as $\{\la_{mn}^{(2)} \colon m,n \in \N^*\}$. Moreover, $\{\psi_{mn}\}_{m,n\in\N^*}$ is also a complete orthogonal basis of $H_\Ga^1(\Om;w)$ satisfying $(\psi_{mn}, \psi_{kl})_{H_\Ga^1(\Om;w)} = \la_{mn}^{(2)}\delta_{mk}\delta_{nl}$.
\end{remark}

For the feedback problems, we distinguish a differential
expression from its homogeneous Neumann realization. For
$\kappa\geq0$, set
\[
\mathscr L_\kappa u
=-\partial_{x_2}(w\partial_{x_2}u)+\kappa^2wu,
\qquad
\mathcal D_{\max}
=\{u\in V_\alpha:
\partial_{x_2}(w\partial_{x_2}u)\in L^2(\Lambda)\}.
\]
No condition at $x_2=1$ is included in $\mathcal D_{\max}$. For $u\in\mathcal D_{\max}$, we have $w\partial_{x_2}u\in H^1(\Lambda)$, so that $\partial_{x_2}u(1)=(w\partial_{x_2}u)(1)$ is well defined. The self-adjoint operator $\mathcal A_m^{(2)}$ in \eqref{12.05.3} is the restriction of $\mathscr L_{m\pi}$ to $\{u\in\mathcal D_{\max}:\partial_{x_2}u(1)=0\}$. In contrast, the differential expression $\mathscr L_{m\pi}$ is used in the damped modal equation below.

\begin{lemma}\label{12.04.L3}
	Let $\al \in (0,1)$ and $\Phi^0 = (\vp^0, \vp^1) \in \mcH$. Let $\Phi(t) = (\vp(\cdot,t), \pt_t\vp(\cdot,t)) = S(t)\Phi^0$ be the mild solution to \eqref{12.03.1}. For each $m \in \N^*$, define the Fourier coefficients (with respect to $x_1$) by
	\begin{equation*}
		\vp_m(x_2, t) = \int_\La \vp(x_1, x_2, t) X_m(x_1)\df x_1, 
	\end{equation*}
	and 
	\begin{equation*}
		\vp_m^0(x_2) = \int_\La \vp^0(x_1, x_2) X_m(x_1) \df x_1, \quad \vp_m^1(x_2) = \int_\La \vp^1(x_1, x_2) X_m(x_1) \df x_1.
	\end{equation*}
	Then the following hold:
	
	\textup{(i)} For every $t \geq 0$, the series expansions
	\begin{equation*}
		\vp(x_1, x_2, t) = \sum_{m=1}^\iy \vp_m(x_2, t) X_m(x_1)  \text{ and }  \pt_t\vp(x_1, x_2, t) = \sum_{m=1}^\iy \pt_t\vp_m(x_2, t) X_m(x_1)
	\end{equation*}
	converge in $H_\Ga^1(\Om;w)$ and $L^2(\Om)$, respectively, and the total energy decomposes as
	\begin{equation}\label{12.04.9}
		E(t) = \sum_{m=1}^\iy E_m(t), 
	\end{equation}
	where 
	\begin{equation*} 
		E_m(t) := \f{1}{2} \int_\La \left( |\pt_t\vp_m(x_2, t)|^2 + \la_m^{(1)} w(x_2) |\vp_m(x_2, t)|^2 + w(x_2) |\pt_{x_2}\vp_m(x_2, t)|^2 \right) \df x_2.
	\end{equation*}

\textup{(ii)} For each $m\in\mathbb N^*$, the map
\[
t\longmapsto
\big(\varphi_m(\cdot,t),\partial_t\varphi_m(\cdot,t)\big)
\]
belongs to $C([0,+\infty);V_\alpha\times L^2(\Lambda))$ and is the unique mild solution of
\begin{equation}\label{12.04.10}
	\begin{cases}
		\partial_{tt}\varphi_m+\mathscr L_{m\pi}\varphi_m=0,
		&\text{in }\Lambda\times(0,+\infty),\\
		\varphi_m(\cdot,t)\in V_\alpha,
		&t\geq0,\\
		\partial_{x_2}\varphi_m(1,t)=-\partial_t\varphi_m(1,t),
		&t>0,\\
		\varphi_m(\cdot,0)=\varphi_m^0,\quad
		\partial_t\varphi_m(\cdot,0)=\varphi_m^1.
	\end{cases}
\end{equation}
The equation and the feedback condition are understood through the modal semigroup for mild solutions; for initial data in the domain of the modal generator, they hold in the corresponding classical and trace senses.
\end{lemma}

\begin{proof}
Let $u\in H_\Gamma^1(\Omega;w)$ and set
\[
u_m(x_2)=\int_\Lambda u(x_1,x_2)X_m(x_1)\,\df x_1.
\]
Since $\{X_m\}_{m\in\mathbb N^*}$ is an orthonormal basis of $L^2(\Lambda)$ satisfying $X_m(0)=X_m(1)=0$ and $\mcA^{(1)}X_m=\lambda_m^{(1)}X_m$, Parseval's identity gives $u_m\in V_\alpha$ and
	\begin{equation*}
		\|u\|_{H_\Ga^1(\Om;w)}^2 = \int_\Om w|\nabla u|^2\df x = \sum_{m=1}^\iy \int_\La \left( \la_m^{(1)} w(x_2) |u_m(x_2)|^2 + w(x_2)|\pt_{x_2}u_m(x_2)|^2 \right) \df x_2.
	\end{equation*}
	Applying this identity to $\vp(\cdot,t)$ and standard Parseval's identity in $L^2(\Om)$ to $\pt_t\vp(\cdot,t)$ immediately gives the convergence of the series and the energy decomposition \eqref{12.04.9}.
	
To prove \textup{(ii)}, fix $m\in\mathbb N^*$. The same Lumer--Phillips argument as in Lemma~\ref{12.04.L2} shows that \eqref{12.04.10} generates a $C_0$-semigroup of contractions on $V_\alpha\times L^2(\Lambda)$ equipped with the modal energy norm
	\[
	\|(u,v)\|_m^2
	=\int_\Lambda\left(
	w|\partial_{x_2}u|^2+\lambda_m^{(1)}w|u|^2+|v|^2
	\right)\,\df x_2.
	\]
In particular, the system admits a unique mild solution. Now assume initially that $\Phi^0 \in D(\mf{A})$, so that $\Phi(t)$ is a classical solution satisfying \eqref{12.03.1}. Multiplying the first equation of \eqref{12.03.1} by $X_m(x_1)$ and integrating over $x_1 \in \La$, using integration by parts twice together with $\vp(0,x_2,t) = \vp(1,x_2,t) = 0$ and $X_m(0) = X_m(1) = 0$, we obtain
	\begin{equation*}
		\pt_{tt}\vp_m - \pt_{x_2}(w\pt_{x_2}\vp_m) + \la_m^{(1)} w \vp_m = 0  \text{ in } L^2(\La) \text{ for all } t \geq 0.
	\end{equation*}
	Similarly, projecting the boundary condition $\pt_{x_2}\vp(x_1,1,t) = -\pt_t\vp(x_1,1,t)$ as well as the initial data onto $X_m(x_1)$ yields \eqref{12.04.10}. By the density of $D(\mf{A})$ in $\mcH$ and the continuity of the solution semigroups, the result extends by standard approximation to all mild solutions with initial data $\Phi^0 \in \mcH$. This completes the proof. 
\end{proof}

\section{Stability}\label{S3}

This section is devoted to proving the resolvent estimate, constructing localized quasimodes near the degenerate boundary, and completing the proof of Theorem~\ref{12.05.T1}.

Throughout this section, $c, C > 0$ denote generic constants depending only on $\al$ (unless otherwise specified), which may vary from line to line.

\subsection{Optimal logarithmic stability}\label{S3.1}
\begin{theorem}\label{12.05.T1}
	The following statements hold.
	
	(i) For every $U\in \mcH$, $\|S(t)U\|_{\mcH}\ra 0$ as $t\ra+\iy$.
		
	(ii) There exists a positive constant $C$, depending only on $\al$, such that for all $U\in D(\mf{A})$ and $t\geq 0$,
		\begin{equation}\label{12.05.16}
			E_U(t):=\f{1}{2}\|S(t)U\|_{\mcH}^2\leq \f{C}{[\log (2+t)]^{2-\al}}\|U\|_{D(\mf{A})}^2,
		\end{equation}
		where
		\begin{equation*}
			\|U\|_{D(\mf{A})}^2=\|U\|_{\mcH}^2+\|\mf{A}U\|_{\mcH}^2.
		\end{equation*}
		
	(iii) This rate is optimal for the indicated graph norm: there exist positive constants $c$ and $C$, depending only on $\al$, such that, for every $t \geq 2$,
		\begin{equation}\label{12.05.17}
			\f{c}{[\log (2+t)]^{2-\al}}\leq \sup_{0\neq U\in D(\mf{A})}\f{E_U(t)}{\|U\|_{D(\mf{A})}^2}\leq \f{C}{[\log (2+t)]^{2-\al}}.
		\end{equation}
		Moreover, $\|S(t)\|_{\mcL(\mcH)}=1$ for every $t\geq 0$. In particular, there is no uniform polynomial energy estimate from $D(\mf{A})$ to $\mcH$, and no uniform exponential stability in the energy space. 
\end{theorem}

\begin{remark}[Comparison with anisotropic degeneracy]
	\label{rem:anisotropic}
	Fix $0<\alpha<1$ and replace $A=x_2^\alpha I_2$ in
	\eqref{12.03.1} by
	$A_{\mathrm{an}}=\operatorname{diag}(1,x_2^\alpha)$.
	Keep the same Dirichlet conditions on $\Gamma$ and the same
	velocity feedback on $\Gamma_2^1$.
	Let $B$ and $T(t)$ denote the corresponding generator and
	contraction semigroup on
	$\mathcal H_{\mathrm{an}}=V_{\mathrm{an}}\times L^2(\Omega)$
	with natural energy norm
	\[
	\|(u,v)\|_{\mathcal H_{\mathrm{an}}}^2
	=\int_\Omega
	\left(|\partial_{x_1}u|^2
	+x_2^\alpha|\partial_{x_2}u|^2+|v|^2\right)\,dx.
	\]
	Here $V_{\mathrm{an}}$ is the completion of
	$C_\Gamma^\infty(\overline\Omega)$ in the displacement
	energy norm.
	
	The horizontal modal expression is
	$P_\kappa u=-(x_2^\alpha u')'+\kappa^2u$ with $\kappa=m\pi$.
	Weighted energy estimates combined with the multiplier
	$2x_2\overline{u'}$ yield
	\[
	\mathrm i\mathbb R\subset\rho(B),
	\qquad
	\|(\mathrm i s-B)^{-1}\|_{\mathcal L(\mathcal H_{\mathrm{an}})}
	\le C_\alpha(1+|s|)^2.
	\]
	The Borichev--Tomilov theorem \cite{Borichev} gives the upper
	bound in the optimal energy estimate
	\[
	\frac{c_\alpha}{1+t}
	\le
	\sup_{0\ne U\in D(B)}
	\frac{\frac12\|T(t)U\|_{\mathcal H_{\mathrm{an}}}^2}
	{\|U\|_{D(B)}^2}
	\le
	\frac{C_\alpha}{1+t},
	\qquad t\ge2,
	\]
	where
	$\|U\|_{D(B)}^2=\|U\|_{\mathcal H_{\mathrm{an}}}^2
	+\|BU\|_{\mathcal H_{\mathrm{an}}}^2$.
	For the lower bound one perturbs a fixed Dirichlet eigenvalue
	of $-(x_2^\alpha z')'$.
	The resulting eigenvalues $\lambda_m$ of $B$ satisfy
	$|\operatorname{Im}\lambda_m|\asymp m$ and
	$-\operatorname{Re}\lambda_m\asymp m^{-2}$.
	Their normalized eigenvectors with $m\asymp\sqrt t$ give
	the matching lower bound.
	Thus the additional tangential degeneracy in
	$A=x_2^\alpha I_2$ changes this polynomial energy scale
	to the optimal logarithmic scale
	$[\log(2+t)]^{-(2-\alpha)}$ in Theorem~\ref{12.05.T1}.
\end{remark}

\subsection{Coercivity and the imaginary-axis resolvent}\label{S3.2}

For each $\ka > 0$, we define the symmetric bilinear form
\begin{equation}\label{12.05.5}
	a_\ka (u,v) := \int_\La w\left( (\pt_{x_2}u)(\pt_{x_2}v)+\ka^2 uv\right)\df x_2, \text{ for all } u,v\in V_\al. 
\end{equation}
For each $\kappa>0$, the homogeneous Neumann realization is
\[
\mathcal A_\kappa^{(2)}u=\mathscr L_\kappa u,
\qquad
D(\mathcal A_\kappa^{(2)})
=\{u\in\mathcal D_{\max}:\partial_{x_2}u(1)=0\}.
\]
The modal energy space is
$\mathcal H_\kappa^{(2)}=V_\alpha\times L^2(\Lambda)$, with
\[
\big((u_1,v_1),(u_2,v_2)\big)_{\mathcal H_\kappa^{(2)}}
=a_\kappa(u_1,u_2)+(v_1,v_2)_{L^2(\Lambda)}.
\]
The feedback generator is instead defined by
\[
\mathfrak A_\kappa^{(2)}(u,v)
=(v,-\mathscr L_\kappa u),
\]
\[
D(\mathfrak A_\kappa^{(2)})
=\{(u,v)\in\mathcal D_{\max}\times V_\alpha:
\partial_{x_2}u(1)=-v(1)\}.
\]
For $\kappa=m\pi$, this is precisely the $m$-th modal generator of the original feedback system.

\begin{lemma}\label{12.05.L1}
	Let $\al\in (0,1)$ and $\ka \geq 1$. For every $u \in V_\al$, we have
	\begin{equation}\label{12.05.6}
		\left(1+\f{1}{(1-\al)(2-\al)}\right)^{-1}\ka^{2-\al} \int_\La u^2\df x_2 \leq a_\ka (u,u), \quad |u(1)|^2 \leq \f{1}{1-\al} a_\ka (u,u). 
	\end{equation}
\end{lemma}

\begin{proof}
	By density, it suffices to prove \eqref{12.05.6} for $u \in C_{\{0\}}^\iy(\ol\La)$. 
	
	Since $u(0) = 0$, for any $x_2 \in (0,1]$, the Cauchy-Schwarz inequality gives
	\begin{equation}\label{12.05.7} 
		\begin{split} 
		|u(x_2)|^2 
		&\leq  \f{x_2^{1-\al}}{1-\al} \int_0^{x_2} w(s)|\pt_{x_2}u(s)|^2\df s.
		\end{split} 
	\end{equation}
	Taking $x_2 = 1$ in \eqref{12.05.7} immediately yields the second inequality in \eqref{12.05.6}:
	\begin{equation*} 
		|u(1)|^2 \leq \f{1}{1-\al} \int_0^1 w(s)|\pt_{x_2}u(s)|^2\df s \leq \f{1}{1-\al} a_\ka(u,u).
	\end{equation*}
	
	To prove the first inequality in \eqref{12.05.6}, since $\ka \geq 1$, we have $\ka^{-1} \in (0,1]$ and we split the integral of $u^2$ over $\La = (0,1)$ at $x_2 = \ka^{-1}$:
	\begin{equation*}
		\int_0^1 u^2(x_2)\df x_2 = \int_0^{\ka^{-1}} u^2(x_2)\df x_2 + \int_{\ka^{-1}}^1 u^2(x_2)\df x_2 =: I_1 + I_2.
	\end{equation*}
	For $I_1$, integrating \eqref{12.05.7} over $x_2 \in (0, \ka^{-1})$ and bounding the inner integral by the integral over $(0,1)$, we obtain
	\begin{equation*}
		I_1 \leq \f{1}{1-\al} \left(\int_0^{\ka^{-1}} x_2^{1-\al}\df x_2\right) \left(\int_0^1 w(s)|\pt_{x_2}u(s)|^2\df s\right) = \f{\ka^{\al-2}}{(1-\al)(2-\al)} \int_0^1 w(s)|\pt_{x_2}u(s)|^2\df s.
	\end{equation*}
	For $I_2$, noting that $1 \leq (\ka x_2)^\al = \ka^\al w(x_2)$ for all $x_2 \in (\ka^{-1}, 1)$, we have
	\begin{equation*}
		I_2 \leq \ka^{\al-2} \int_{\ka^{-1}}^1 \ka^2 w(x_2) u^2(x_2)\df x_2 \leq \ka^{\al-2} \int_0^1 \ka^2 w(x_2) u^2(x_2)\df x_2.
	\end{equation*}
	Combining the estimates for $I_1$ and $I_2$ yields
	\begin{equation*}
		\begin{split}
			\int_\La u^2\df x_2 = I_1 + I_2 
			&\leq \f{\ka^{\al-2}}{(1-\al)(2-\al)} \int_\La w|\pt_{x_2}u|^2\df x_2 + \ka^{\al-2} \int_\La \ka^2 w u^2\df x_2 \\
			&\leq \left(1 + \f{1}{(1-\al)(2-\al)}\right) \ka^{\al-2} a_\ka(u,u).
		\end{split}
	\end{equation*}
	Multiplying both sides by $(1 + \f{1}{(1-\al)(2-\al)})^{-1} \ka^{2-\al}$ gives the first inequality in \eqref{12.05.6}. This completes the proof.
\end{proof}

\begin{proposition}\label{12.05.P1}
	The generator $\mf{A}$ (extended to the natural complexification of $\mcH$) satisfies $\im \R\s \rho(\mf{A})$ and 
	\begin{equation}\label{12.05.8}
		\left\|(\im s-\mf{A})^{-1}\right\|_{\mcL(\mcH)}\leq C_1\exp\left(C_2(1+|s|)^\f{2}{2-\al}\right),  \text{ for all }s\in\R, 
	\end{equation}
	where the positive constants $C_1,C_2$ depend only on $\al$, and $\im=\sqrt{-1}$. 
\end{proposition}

\begin{proof}
	Throughout the proof of this proposition, all function spaces are understood to be complexified (over $\mathbb{C}$). We solve the one-dimensional modal resolvent problem for each $\ka = m\pi$ ($m\in\N^*$) and derive explicit estimates in terms of $\ka$ and $s$.

	For $F=(f,g)\in \mcH_\ka^{(2)}$, the resolvent equation 
	\begin{equation*}
		\left(\im s-\mf{A}_\ka^{(2)}\right) (u,v)=F,  \text{ for } (u,v)\in D(\mf{A}_\ka^{(2)}),
	\end{equation*}
	is equivalent to 
\begin{equation}\label{12.05.9}
	\begin{cases}
		v=\mathrm i s u-f,\\
		(\mathscr L_\kappa-s^2)u=g+\mathrm i s f
		\quad\text{in }L^2(\Lambda),\\
		\partial_{x_2}u(1)+\mathrm i s u(1)=f(1).
	\end{cases}
\end{equation}
	The corresponding weak formulation for $u\in V_\al$ is given by
	\begin{equation}\label{12.05.10}
		a_\ka (u,v)-s^2 (u,v)_{L^2(\La)}+\im s u(1)\ol{v(1)}=(g+\im s f, v)_{L^2(\La)}+f(1)\ol{v(1)},  \text{ for all } v\in V_\al.
	\end{equation}

	We divide the proof into five steps.
	
	\textit{Step 1}. Existence and uniqueness at each fixed $\ka = m\pi$ and $s \in \R$.
	
	Equip $V_\al$ with the inner product $a_\ka(\cdot,\cdot)$, whose induced norm is equivalent to $\|\cdot\|_{V_\al}$ (since $w \in L^\iy(\La)$). Consider the sesquilinear form $\mcB_{\ka,s}: V_\al \ts V_\al \ra \mathbb{C}$ defined by the left-hand side of \eqref{12.05.10}:
	\begin{equation*}
		\mcB_{\ka,s}(u,v) = a_\ka(u,v) - s^2 (u,v)_{L^2(\La)} + \im s u(1)\ol{v(1)},  \text{ for } u,v \in V_\al.
	\end{equation*}
	By the one-dimensional counterpart of Lemma~\ref{12.03.L2} (see Remark~\ref{12.04.R1}), the embedding $V_\al \hra L^2(\La)$ is compact, so the mass term $-s^2(u,v)_{L^2(\La)}$ defines a compact operator on $V_\al$. Moreover, by the one-dimensional trace inequality \eqref{12.05.6}, the boundary term $\im s u(1)\ol{v(1)}$ induces a bounded rank-one (hence compact) operator on $V_\al$.  Consequently, the bounded linear operator associated with $\mcB_{\ka,s}$ is a compact perturbation of the Riesz isomorphism induced by $a_\ka(\cdot,\cdot)$, and is therefore Fredholm of index zero.
	
	By the Fredholm alternative, to show that \eqref{12.05.10} admits a unique solution $u \in V_\al$ for every $F = (f,g) \in \mcH_\ka^{(2)}$, it suffices to prove that the homogeneous problem $\mcB_{\ka,s}(u,v) = 0$ for all $v \in V_\al$ admits only the trivial solution $u = 0$. Suppose $\mcB_{\ka,s}(u,v) = 0$ for all $v \in V_\al$. Taking $v = u$ yields
	\begin{equation*}
		a_\ka(u,u) - s^2 \|u\|_{L^2(\La)}^2 + \im s |u(1)|^2 = 0.
	\end{equation*}
	If $s = 0$, this directly gives $a_\ka(u,u) = 0$, so $u = 0$. If $s \neq 0$, taking the imaginary part gives $s|u(1)|^2 = 0$, hence $u(1) = 0$. From \eqref{12.05.9} with $f = g = 0$, we also have $\pt_{x_2}u(1) = -\im s u(1) = 0$ and $-\pt_{x_2}(w\pt_{x_2}u) + (\ka^2 w - s^2)u = 0$ in $\La$. Since $w(x_2) = x_2^\al > 0$ on $(0,1]$, standard uniqueness for linear ordinary differential equations with zero Cauchy data at $x_2 = 1$ implies $u \equiv 0$ in $\La$. Thus, for every $F = (f,g) \in \mcH_\ka^{(2)}$, there exists a unique $u \in V_\al$ solving \eqref{12.05.10}; setting $v := \im s u - f$, we conclude from \eqref{12.05.9} that $(u,v) \in D(\mf{A}_\ka^{(2)})$ is the unique solution to $(\im s - \mf{A}_\ka^{(2)})(u,v) = F$. In particular, $\im\R \s \rho(\mf{A}_\ka^{(2)})$. Moreover, the dissipativity identity (noting that $\Real(\im s\|(u,v)\|_{\mcH_\ka^{(2)}}^2)=0$ and $(\pt_{x_2}u)(1)=-v(1)$) gives the useful relation
	\begin{equation}\label{12.05.11}
		\begin{split}  
			|v(1)|^2
			&= \Real \left((\im s-\mf{A}_\ka^{(2)})(u,v), (u,v)\right)_{\mcH_\ka^{(2)}}\\
			&\leq \left(a_\ka(f,f)+\|g\|_{L^2(\La)}^2\right)^\f{1}{2}\left(a_\ka(u,u)+\|v\|_{L^2(\La)}^2\right)^\f{1}{2}. 
		\end{split} 
	\end{equation}

	\textit{Step 2}. A fixed neighborhood of zero frequency, i.e., $|s| \leq s_0$.
	
	Set $C_H := \f{1}{(1-\al)(2-\al)}$. Integrating \eqref{12.05.7} over $x_2 \in \La = (0,1)$ gives
	\begin{equation*}
		\int_\La |u|^2\df x_2 \leq C_H \int_\La w|\pt_{x_2}u|^2\df x_2 \leq C_H a_\ka(u,u).
	\end{equation*}
	Choose $s_0 = (2C_H)^{-\f{1}{2}} > 0$. If $|s| \leq s_0$, taking the real part of \eqref{12.05.10} with $v=u$ and applying \eqref{12.05.6} together with the inequality above yields
	\begin{equation*}
		\f{1}{2}a_\ka(u,u) \leq \|g+\im s f\|_{L^2(\La)}\|u\|_{L^2(\La)} + |f(1)||u(1)| \leq C\left(a_\ka(f,f)+\|g\|_{L^2(\La)}^2\right)^{\f{1}{2}} a_\ka(u,u)^{\f{1}{2}}.
	\end{equation*}
	Hence $a_\ka(u,u)^{\f{1}{2}} \leq C(a_\ka(f,f)+\|g\|_{L^2(\La)}^2)^{\f{1}{2}}$. Using $v = \im s u - f$ from \eqref{12.05.9} together with $|s| \leq s_0$, we also have $\|v\|_{L^2(\La)} \leq |s|\|u\|_{L^2(\La)} + \|f\|_{L^2(\La)} \leq C(a_\ka(f,f)+\|g\|_{L^2(\La)}^2)^{\f{1}{2}}$. Thus,
	\begin{equation*}
		\left(a_\ka(u,u)+\|v\|_{L^2(\La)}^2\right)^{\f{1}{2}} \leq C\left(a_\ka(f,f)+\|g\|_{L^2(\La)}^2\right)^{\f{1}{2}}, 
	\end{equation*}
	where the positive constants $C$ depend only on $\al$.
	
	\textit{Step 3}. Large horizontal frequency, i.e., $\ka \geq K R^{\f{2}{2-\al}}$.
	
	Let $R = 1 + |s|$, and choose $K = K(\al) \geq 1$ sufficiently large so that $(1 + \f{1}{(1-\al)(2-\al)})^{-1} K^{2-\al} \geq 2$. If $\ka \geq K R^{\f{2}{2-\al}}$, then $\ka^{2-\al} \geq K^{2-\al} R^2 \geq K^{2-\al} s^2$, so Lemma~\ref{12.05.L1} implies $s^2 \|u\|_{L^2(\La)}^2 \leq \f{1}{2}a_\ka(u,u)$, and hence $\f{1}{2}a_\ka(u,u) \leq a_\ka(u,u) - s^2\|u\|_{L^2(\La)}^2$. Moreover, applying \eqref{12.05.6} to both $u$ and $f$ yields
	\begin{equation*}
		\begin{split}
			\left|(g+\im s f, u)_{L^2(\La)}\right|
			&\leq C\left(\ka^{-\f{2-\al}{2}}\|g\|_{L^2(\La)} + |s|\ka^{-(2-\al)}a_\ka(f,f)^{\f{1}{2}}\right)a_\ka(u,u)^{\f{1}{2}}\\
			&\leq C\left(a_\ka(f,f) + \|g\|_{L^2(\La)}^2\right)^{\f{1}{2}} a_\ka(u,u)^{\f{1}{2}},
		\end{split}
	\end{equation*}
	because $\ka \geq 1$ and $|s|\ka^{-\f{2-\al}{2}} \leq R \cdot K^{-\f{2-\al}{2}} R^{-1} = K^{-\f{2-\al}{2}} \leq 1$ in this regime. The boundary term $|f(1)||u(1)|$ is bounded by $C a_\ka(f,f)^{\f{1}{2}} a_\ka(u,u)^{\f{1}{2}}$ via the trace inequality in \eqref{12.05.6}. Taking the real part of \eqref{12.05.10} with $v=u$ therefore gives
	\begin{equation*}
		a_\ka(u,u)^{\f{1}{2}} \leq C\left(a_\ka(f,f) + \|g\|_{L^2(\La)}^2\right)^{\f{1}{2}}.
	\end{equation*}
	Using $v = \im s u - f$ from \eqref{12.05.9} together with \eqref{12.05.6} and $|s|\ka^{-\f{2-\al}{2}} \leq 1$, we also obtain $\|v\|_{L^2(\La)} \leq |s|\|u\|_{L^2(\La)} + \|f\|_{L^2(\La)} \leq C|s|\ka^{-\f{2-\al}{2}} a_\ka(u,u)^{\f{1}{2}} + C a_\ka(f,f)^{\f{1}{2}} \leq C(a_\ka(f,f) + \|g\|_{L^2(\La)}^2)^{\f{1}{2}}$. Consequently,
	\begin{equation*}
		\left(a_\ka(u,u) + \|v\|_{L^2(\La)}^2\right)^{\f{1}{2}} \leq C\left(a_\ka(f,f) + \|g\|_{L^2(\La)}^2\right)^{\f{1}{2}},
	\end{equation*}
	where all positive constants $C$ depend only on $\al$.
	
	\textit{Step 4}. The remaining frequencies, i.e., $|s| > s_0$ and $\ka < K R^{\f{2}{2-\al}}$. 
	
	It remains to treat $|s| > s_0$ and $\ka < K R^{\f{2}{2-\al}}$. Put
	\begin{equation*}
		\mu = 1 + \ka + |s| \leq C R^{\f{2}{2-\al}}, \quad Z(x_2) =
		\begin{pmatrix}
			\mu u(x_2)\\
			w(x_2)\pt_{x_2}u(x_2) 
		\end{pmatrix}.
	\end{equation*}
	Then the second-order equation in \eqref{12.05.9} is equivalent to the first-order system
	\begin{equation}\label{12.05.12}
		Z'(x_2) = B(x_2)Z(x_2) +
		\begin{pmatrix}
			0\\
			-(g + \im s f)
		\end{pmatrix}, \quad B(x_2) :=
		\begin{pmatrix}
			0 & \mu x_2^{-\al}\\
			\mu^{-1}(\ka^2 x_2^\al - s^2) & 0
		\end{pmatrix}. 
	\end{equation}
	Since $\al \in (0,1)$, we have $\int_0^1 x_2^{-\al}\df x_2 = \f{1}{1-\al} < +\iy$ and $\mu^{-1}(\ka^2 + s^2) \leq \mu$, which implies
	\begin{equation*}
		\int_0^1 \|B(x_2)\|\df x_2 \leq C\mu.
	\end{equation*}
	Note that there is no unproved regularity issue at the degenerate endpoint $x_2 = 0$: since $w\pt_{x_2}u \in H^1(\La)$ is continuous on $[0,1]$ and $\pt_{x_2}u = x_2^{-\al}(w\pt_{x_2}u) \in L^1(\La)$ (with $u(0)=0$), the integral representation $Z(x_2) = Z(1) - \int_{x_2}^1 Z'(y)\df y$ extends continuously up to $x_2 = 0$. Applying backward Gronwall's inequality to \eqref{12.05.12} yields
	\begin{equation}\label{12.05.13}
		M_Z = \sup_{x_2\in[0,1]} |Z(x_2)| \leq Ce^{C\mu}\left(|Z(1)| + \|g + \im s f\|_{L^1(\La)}\right). 
	\end{equation}
	
	Directly from the definition of $Z$, we obtain
	\begin{equation*}
		\int_\La w|\pt_{x_2}u|^2\df x_2 \leq \f{1}{1-\al}M_Z^2, \quad \ka^2\int_\La w|u|^2\df x_2 \leq M_Z^2, 
	\end{equation*}
	and 
	\begin{equation*}
		\|v\|_{L^2(\La)} \leq |s|\|u\|_{L^2(\La)} + \|f\|_{L^2(\La)} \leq M_Z + C\|F\|_{\mcH_\ka^{(2)}}. 
	\end{equation*}
	At $x_2 = 1$, using $(w\pt_{x_2}u)(1) = \pt_{x_2}u(1) = f(1) - \im s u(1)$ gives $|Z(1)| \leq C\mu|u(1)| + C\|F\|_{\mcH_\ka^{(2)}}$. Furthermore, $\|g + \im s f\|_{L^1(\La)} \leq \|g + \im s f\|_{L^2(\La)} \leq C\mu \|F\|_{\mcH_\ka^{(2)}}$. Substituting these bounds into \eqref{12.05.13}, squaring both sides, and absorbing polynomial factors of $\mu$ into the exponential factor $e^{C\mu}$, we deduce
	\begin{equation}\label{12.05.14}
		\|(u,v)\|_{\mcH_\ka^{(2)}}^2 = a_\ka(u,u) + \|v\|_{L^2(\La)}^2 \leq C e^{C\mu}\left(|u(1)|^2 + \|F\|_{\mcH_\ka^{(2)}}^2\right). 
	\end{equation}
	
	On the other hand, since $|s| > s_0$ and $\im s u(1) = v(1) + f(1)$, using \eqref{12.05.11} and the trace inequality \eqref{12.05.6} for $f$ yields
	\begin{equation*} 
		|u(1)|^2 \leq C\left(|v(1)|^2 + |f(1)|^2\right) \leq C\left(\|F\|_{\mcH_\ka^{(2)}} \|(u,v)\|_{\mcH_\ka^{(2)}} + \|F\|_{\mcH_\ka^{(2)}}^2\right).
	\end{equation*}
	Assuming $F \neq 0$ (the case $F = 0$ is trivial by Step~1) and inserting this estimate into \eqref{12.05.14}, we obtain for $X = \|(u,v)\|_{\mcH_\ka^{(2)}}  \|F\|_{\mcH_\ka^{(2)}}^{-1}$ the quadratic inequality $X^2 \leq C e^{C\mu}(X + 1)$, which implies $X \leq C e^{C\mu}$. Since $\mu \leq C R^{\f{2}{2-\al}}$, we conclude that
	\begin{equation*}
		\left(a_\ka(u,u) + \|v\|_{L^2(\La)}^2\right)^{\f{1}{2}} \leq C e^{C\mu} \left(a_\ka(f,f) + \|g\|_{L^2(\La)}^2\right)^{\f{1}{2}} \leq C e^{C R^{\f{2}{2-\al}}} \left(a_\ka(f,f) + \|g\|_{L^2(\La)}^2\right)^{\f{1}{2}},
	\end{equation*}
	where all positive constants $C$ depend only on $\al$.
	
	\textit{Step 5}. Reconstruction of the full resolvent.
	
	Combining Steps~2-4, for every $s \in \R$ and every $m \in \N^*$ (with $\ka = m\pi$), the modal resolvent $(\im s - \mf{A}_\ka^{(2)})^{-1}$ exists and satisfies the uniform-in-$m$ bound
	\begin{equation}\label{12.05.15}
		\|U_m\|_{\mcH_{m\pi}^{(2)}} \leq C_1 \exp\left(C_2(1+|s|)^{\f{2}{2-\al}}\right) \|F_m\|_{\mcH_{m\pi}^{(2)}},
	\end{equation}
	where $C_1, C_2 > 0$ depend only on $\al$, and for any $F = (f,g) \in \mcH$, $F_m := (f_m, g_m) \in \mcH_{m\pi}^{(2)}$ denotes its $m$-th Fourier mode with respect to $\{X_m\}_{m\in\N^*}$, with $U_m = (u_m, v_m) := (\im s - \mf{A}_{m\pi}^{(2)})^{-1} F_m \in D(\mf{A}_{m\pi}^{(2)})$.
	
	By Parseval's identity (as in the proof of Lemma~\ref{12.04.L3}), we have
	\begin{equation*}
		\|F\|_{\mcH}^2 = \sum_{m=1}^\iy \|F_m\|_{\mcH_{m\pi}^{(2)}}^2 < +\iy.
	\end{equation*}
	Summing the square of \eqref{12.05.15} over all $m \in \N^*$ shows that the reconstructed series
	\begin{equation*}
		U(x_1, x_2) = (u(x_1,x_2), v(x_1,x_2)) = \sum_{m=1}^\iy \big(u_m(x_2), v_m(x_2)\big) X_m(x_1)
	\end{equation*}
	converges in $\mcH$ and satisfies
	\begin{equation*}
		\|U\|_{\mcH} = \left(\sum_{m=1}^\iy \|U_m\|_{\mcH_{m\pi}^{(2)}}^2\right)^{\f{1}{2}} \leq C_1 \exp\left(C_2(1+|s|)^{\f{2}{2-\al}}\right) \|F\|_{\mcH}.
	\end{equation*}
	
	We next verify that $U \in D(\mf{A})$ and $(\im s - \mf{A})U = F$. Since $\mf{A}_{m\pi}^{(2)} U_m = \im s U_m - F_m$ for each $m \in \N^*$, the sequence $\{\mf{A}_{m\pi}^{(2)} U_m\}_{m\in\N^*}$ is also square-summable in the modal energy norms:
	\begin{equation*}
		\sum_{m=1}^{\infty}
	\left(a_{m\pi}(v_m,v_m)
	+\|\mathscr L_{m\pi}u_m\|_{L^2(\Lambda)}^2\right)
	=\sum_{m=1}^{\infty}
	\|\mathrm i sU_m-F_m\|_{\mathcal H_{m\pi}^{(2)}}^2
	<\infty.
	\end{equation*}
In particular, $v = \sum_{m=1}^\infty v_m X_m \in H_\Ga^1(\Om;w)$. Testing against functions in $C_0^\infty(\Om)$ gives
	\[
	\operatorname{div}(w\nabla u)
	=-\sum_{m=1}^{\infty}
	(\mathscr L_{m\pi}u_m)X_m
	\quad\text{in }L^2(\Omega).
	\] 
Moreover, let $U^{(N)} = (u^{(N)}, v^{(N)}) := \sum_{m=1}^N (u_m, v_m) X_m$ denote the $N$-th partial sum. Because $\pt_{x_2}u_m(1) = -v_m(1)$ for each $m$, Green's formula \eqref{12.04.5} gives
	\begin{equation*}
		\int_\Om \Div(w\nabla u^{(N)})\psi\df x + \int_\Om w\nabla u^{(N)} \cdot \nabla \psi\df x = -\int_{\Ga_2^1} v^{(N)}\psi\df x_1,  \text{ for all } \psi \in H_\Ga^1(\Om;w).
	\end{equation*}
Passing to the limit as $N \ra \iy$ (using $u^{(N)} \ra u$ in $H_\Ga^1(\Om;w)$, $\Div(w\nabla u^{(N)}) \ra \Div(w\nabla u)$ in $L^2(\Om)$, and the continuity of the trace map $T: H_\Ga^1(\Om;w) \ra L^2(\Ga_2^1)$ from Lemma~\ref{12.04.L1}), we deduce that $\f{\pt u}{\pt\nu_w} = -v$ on $\Ga_2^1$. Hence $U \in D(\mf{A})$ and $(\im s - \mf{A})U = F$. Finally, uniqueness holds mode by mode: if $(\im s - \mf{A})U = 0$ for some $U \in D(\mf{A})$, projecting onto each $X_m$ yields $(\im s - \mf{A}_{m\pi}^{(2)})U_m = 0$, so $U_m = 0$ for all $m \in \N^*$ by Step~1, and thus $U = 0$. This proves both $\im\R \s \rho(\mf{A})$ and the resolvent estimate \eqref{12.05.8}. This completes the proof of the proposition. 
\end{proof}

\subsection{Logarithmic decay and strong stability}\label{S3.3}

\begin{proof}[Proof of Theorem~\ref{12.05.T1} (i) and (ii)]
	We apply the quantitative bounded-semigroup theorem of \cite[Theorem~5]{Batty}.
	
	In the notation adapted to $S(t) = e^{t\mf{A}}$, if $S(t)$ is a contraction semigroup satisfying $\im\R \cap \si(\mf{A}) = \es$ and admitting an increasing resolvent majorant $M(r)$ on $\im[-r, r]$, then for all sufficiently large $t$,
	    \begin{equation*}
		\left\|S(t)(I-\mf{A})^{-1}\right\|_{\mcL(\mcH)} \leq \f{C}{M_{\log}^{-1}\left(\f{t}{C}\right)}, \quad M_{\log}(r) = M(r)\left[\log(1+M(r)) + \log(1+r)\right],
	\end{equation*}
	where $M_{\log}^{-1}$ denotes the inverse function of $M_{\log}$. 
	By Proposition~\ref{12.05.P1}, these hypotheses hold with $M(r) = C_0 e^{C_0(1+r)^{\f{2}{2-\al}}}$ for a sufficiently large constant $C_0 > 0$. Consequently, there exists $C_1 > 0$ such that
	\begin{equation*}
		M_{\log}(r) \leq C_1(1+r)^{\f{2}{2-\al}}e^{C_1(1+r)^{\f{2}{2-\al}}} \leq C_1 e^{(C_1+1)(1+r)^{\f{2}{2-\al}}}, \text{ for all } r \geq 0.
	\end{equation*}
	Setting $r_0 := \de[\log(2+t)]^{\f{2-\al}{2}}$ with a sufficiently small fixed $\de > 0$, we have $(C_1+1)(1+r_0)^{\f{2}{2-\al}} \leq \f{1}{2}\log(2+t)$ for all sufficiently large $t$, and hence
	\begin{equation*}
		M_{\log}(r_0) \leq C_1(2+t)^\f{1}{2} \leq \f{t}{C}.
	\end{equation*}
	Since $M_{\log}$ is strictly increasing on $[0,+\iy)$, applying $M_{\log}^{-1}$ to both sides yields
	\begin{equation*}
		M_{\log}^{-1}\left(\f{t}{C}\right) \geq r_0 = \de\left[\log(2+t)\right]^{\f{2-\al}{2}}
	\end{equation*}
	for all sufficiently large $t$. Substituting this lower bound into the semigroup estimate gives, for any $U \in D(\mf{A})$,
	\begin{equation*}
		\|S(t)U\|_{\mcH} = \left\|S(t)(I-\mf{A})^{-1}(I-\mf{A})U\right\|_{\mcH} \leq \f{C}{\de\left[\log(2+t)\right]^{\f{2-\al}{2}}}\left\|(I-\mf{A})U\right\|_{\mcH}.
	\end{equation*}
	Since $\|(I-\mf{A})U\|_{\mcH}^2 \leq 2\left(\|U\|_{\mcH}^2 + \|\mf{A}U\|_{\mcH}^2\right) = 2\|U\|_{D(\mf{A})}^2$, squaring both sides proves \eqref{12.05.16} for all sufficiently large $t$. The contraction property $\|S(t)\|_{\mcL(\mcH)} \leq 1$ then extends \eqref{12.05.16} to all $t \geq 0$ after enlarging the constant $C$. This establishes (ii).
	
	To prove (i), note first that \eqref{12.05.16} implies $\|S(t)U\|_{\mcH} \ra 0$ as $t \ra +\iy$ for every $U \in D(\mf{A})$. For an arbitrary $U \in \mcH$, by the density of $D(\mf{A})$ in $\mcH$, we may choose a sequence $\{U_n\}_{n=1}^{\iy} \subset D(\mf{A})$ such that $\|U - U_n\|_{\mcH} \ra 0$ as $n \ra \iy$. Using the contraction property of $S(t)$, we have
	\begin{equation*}
		\|S(t)U\|_{\mcH} \leq \|S(t)(U - U_n)\|_{\mcH} + \|S(t)U_n\|_{\mcH} \leq \|U - U_n\|_{\mcH} + \|S(t)U_n\|_{\mcH}.
	\end{equation*}
	Taking $\limsup$ as $t\ra+\iy$, and then letting $n \ra \iy$, yields $\lim_{t \ra +\iy}\|S(t)U\|_{\mcH} = 0$, which completes the proof of (i).
\end{proof}

\subsection{Quasimodes near the degenerate boundary and optimality}\label{S3.4}

We carry out the localization argument explicitly, as it is essential for distinguishing optimal logarithmic decay from a merely non-sharp upper bound.

\begin{lemma}\label{12.05.L2}
There exist $\la_*>0$ and a real-valued, $L^2$-normalized function $U_*$ on $(0,\iy)$ such that, in the form sense, 
	\begin{equation}\label{12.05.18}
		-\pt_{x_2}(x_2^\al \pt_{x_2}U_*)+x_2^\al U_*=\la_*U_*, \quad U_*(0)=0. 
	\end{equation}
	Moreover, for every $\ga\in (0,1)$, 
	\begin{equation}\label{12.05.19}
		\int_1^\iy e^{2\ga x_2}x_2^\al \left(|\pt_{x_2}U_*|^2+|U_*|^2\right)\,\df x_2<+\iy. 
	\end{equation}
\end{lemma}

\begin{proof}
Put $C_H=((1-\alpha)(2-\alpha))^{-1}$. Denote by $W_\al$ the closure of $C_0^\iy(0,\iy)$ with respect to the norm $(\|U\|_{L^2(0,\iy)}^2+q(U))^\f{1}{2}$, where
	\begin{equation*}
		q(U)=\int_0^\iy x_2^\al \left(|\pt_{x_2}U|^2+|U|^2\right)\,\df x_2. 
	\end{equation*}  
The trace at zero vanishes by the weighted Cauchy-Schwarz argument used in \eqref{12.05.7}. Bounded subsets of $W_\al$ have uniformly small $L^2$ mass near zero, since
	\begin{equation*}
		\int_0^\de |U|^2\,\df x_2\leq C_H\de^{2-\al}q(U), \text{ for } \de \in (0,1],
	\end{equation*}
	and uniformly small mass at infinity, since
	\begin{equation*}
		\int_R^\iy |U|^2\,\df x_2\leq R^{-\al} q(U) \quad \text{for } R\geq 1. 
	\end{equation*}
	On every compact subinterval $[\de,R] \subset (0,\iy)$, ordinary $H^1$ compactness applies. By a standard diagonal argument, the embedding $W_\al\hra L^2(0,\iy)$ is compact. Moreover, setting $\de=R=1$ in the above estimates gives $\|U\|_{L^2(0,\iy)}^2\leq (C_H+1)q(U)$. The direct method of the calculus of variations therefore yields a real, $L^2$-normalized minimizer $U_* \in W_\al$ of the Rayleigh quotient $\f{q(U)}{\|U\|_{L^2(0,\iy)}^2}$, with a positive minimum $\la_* \geq (C_H+1)^{-1}$. Its Euler-Lagrange equation is precisely \eqref{12.05.18}.
	
	Fix $0<\ga<1$. Choose $R_0>1$ so large that 
	\begin{equation*}
		(1-\ga^2)x_2^\al-\la_*\geq \f{1}{2}(1-\ga^2)x_2^\al, \text{ for } x_2\geq R_0. 
	\end{equation*}
Let $\eta\in C^\iy([0,\iy))$ with $0\leq \eta\leq 1$ be a cut-off function such that $\eta=0$ for $x_2\leq R_0$ and $\eta=1$ for $x_2\geq R_0+1$.  For each $R\geq R_0+1$, set	$\theta_R(x_2)=\eta(x_2)e^{\gamma\min\{x_2,R\}}$. Multiplication by $\theta_R$ and by $\theta_R^2$ maps $W_\alpha$ continuously into itself.
In particular, $\theta_R^2U_*\in W_\alpha$ is an admissible test function. Testing the eigenvalue equation \eqref{12.05.18} with $\theta_R^2(x_2)U_*$ and completing the derivative square gives the exact identity
	\begin{equation}\label{12.06.1}
		\int_0^\iy x_2^\al |(\theta_R U_*)'|^2\,\df x_2+\int_0^\iy (x_2^\al-\la_*)\theta_R^2|U_*|^2\,\df x_2=\int_0^\iy x_2^\al |\theta_R'|^2|U_*|^2\,\df x_2. 
	\end{equation}
Outside the fixed transition interval $[R_0, R_0+1]$, we have $|\theta_R'| \leq \ga\theta_R$, while on $[R_0, R_0+1]$ all extra terms are bounded independently of $R$. Hence 
	\begin{equation*}
		\int_0^\iy x_2^\al |(\theta_R U_*)'|^2\,\df x_2+\int_0^\iy \left((1-\ga^2)x_2^\al-\la_*\right)\theta_R^2 |U_*|^2\,\df x_2\leq C, 
	\end{equation*}
	where the positive constant $C$ depends only on $\ga$ (and $\al, \la_*$). The choice of $R_0$ gives a uniform bound for both nonnegative terms. Fatou's lemma yields the exponentially weighted bound for $U_*$. Applying $\theta_R U_*'=(\theta_R U_*)'-\theta_R' U_*$ also bounds the weighted derivative; passing to the limit as $R\ra+\iy$ gives \eqref{12.05.19}. The remaining finite interval $[1, R_0+1]$ has finite weighted energy by the form-domain definition.
\end{proof}

The following proposition provides a sequence of exponentially accurate quasimodes.

\begin{proposition}\label{12.06.P1}  
Work in the complexification of $\mcH$ and use the same notation for the complexified generator. Set $\kappa_m=m\pi$ for $m\in\mathbb N^*$. There exist positive constants $c$ and $C$, depending only on $\alpha$, such that, for every sufficiently large $m$, there exist $V_m\in D(\mf{A})$ and $s_m>0$ satisfying
	\begin{align}
		&\|V_m\|_{\mcH}= 1, \quad s_m=\la_*^{\f{1}{2}} \ka_m^{\f{2-\al}{2}}, \label{12.06.2}\\
		&\left\|(\mf{A}-\im s_m)V_m\right\|_{\mcH} \leq Ce^{-c\ka_m}, \label{12.06.3}\\
		&c\ka_m^{2-\al}\leq \|V_m\|_{D(\mf{A})}^2\leq C\ka_m^{2-\al}. \label{12.06.4}
	\end{align}
\end{proposition}

\begin{proof}
Choose $\zeta\in C^\iy([0,1])$ with $0\leq \zeta\leq 1$ such that $\zeta=1$ on $[0,\f{1}{4}]$ and $\zeta=0$ on $[\f{1}{2},1]$. For $\ka=\ka_m$, set 
	\begin{equation*}
		b_\ka(x_2)=\ka^{\f{1}{2}} U_*(\ka x_2), \quad q_\ka(x_2)=\zeta(x_2)b_\ka(x_2),\quad s_\ka^2=\la_*\ka^{2-\al}. 
	\end{equation*}
	A change of variables in \eqref{12.05.18} gives the exact relation
\[
\mathscr L_\kappa b_\kappa=s_\kappa^2b_\kappa
\quad\text{in }(0,1).
\]
The cutoff residual is therefore
\begin{equation}\label{12.06.5}
	r_\kappa:=(\mathscr L_\kappa-s_\kappa^2)q_\kappa
	=-2w\zeta'\partial_{x_2}b_\kappa
	-(w\zeta')'b_\kappa.
\end{equation}
The residual is supported in $[\f{1}{4}, \f{1}{2}]$, where all cutoff coefficients are bounded independently of $\ka$. Using \eqref{12.05.19} with a fixed $0<\ga<1$, we estimate, for all sufficiently large $\ka$,
	\begin{equation*}
		\begin{split}
			\int_{\f{1}{4}}^{\f{1}{2}} |\pt_{x_2}b_\ka|^2\,\df x_2
			&=\ka^2\int_{\f{\ka}{4}}^{\f{\ka}{2}} |\pt_{x_2}U_*|^2\,\df x_2\leq 4^\al \ka^{2-\al}e^{-\f{1}{2}\ga\ka}\int_1^\iy e^{2\ga x_2}x_2^\al |\pt_{x_2}U_*|^2\,\df x_2\leq C\ka^{2-\al}e^{-\f{1}{2}\ga\ka}, \\
			\int_{\f{1}{4}}^\iy |b_\ka|^2\,\df x_2
			&=\int_{\f{\ka}{4}}^\iy |U_*|^2\,\df x_2\leq C\ka^{-\al} e^{-\f{1}{2}\ga\ka}.
		\end{split}
	\end{equation*}
	Absorbing fixed powers of $\ka$ into a smaller exponential rate yields
	\begin{equation}\label{12.06.6}
		\|r_\ka\|_{L^2(0,1)}\leq Ce^{-c\ka},\quad \|q_\ka\|_{L^2(0,1)}\ra 1 \text{ as } \ka\ra+\iy. 
	\end{equation}
Here $q_\ka\in V_\al$ vanishes at $x_2=0$ in the trace sense, while both $q_\ka$ and $\pt_{x_2}q_\ka$ vanish near the top boundary $x_2=1$. Integrating by parts in the form sense (with no boundary contribution at $x_2=0$ since $q_\ka\in V_\al$) gives
	\begin{equation*}
		a_\ka(q_\ka,q_\ka)=s_\ka^2\|q_\ka\|_{L^2(0,1)}^2+(r_\ka, q_\ka)_{L^2(0,1)}. 
	\end{equation*}
	In particular, with $s_m = s_{\ka_m}$, the state
	\begin{equation*}
		W_m=(X_mq_{\ka_m},\im s_m X_mq_{\ka_m})
	\end{equation*}
belongs to $D(\mf{A})$: it satisfies the required Dirichlet trace condition at $x_2=0$, its elliptic component lies in $L^2(\Om)$, and both sides of the top feedback boundary condition at $x_2=1$ vanish. Furthermore, from \eqref{12.06.6}, we obtain 
	\begin{equation*}
		(\mf{A}-\im s_m)W_m=(0,-X_mr_{\ka_m}), \quad \|W_m\|_{\mcH}^2=2s_m^2\|q_{\ka_m}\|_{L^2(0,1)}^2+(r_{\ka_m},q_{\ka_m})_{L^2(0,1)} = (2+o(1))s_m^2. 
	\end{equation*}
Set $V_m=W_m/\|W_m\|_{\mcH}$. The normalization and the definition of $s_m$ give \eqref{12.06.2}. By \eqref{12.06.6}, we also obtain \eqref{12.06.3} from the estimate
\begin{equation*}
\Vert{}(\mathfrak{A} - \im s_m)V_m\Vert{}_\mcH = \frac{\Vert{}r_{\kappa_m}\Vert{}_{L^2(0,1)}}{\Vert{}W_m\Vert{}_\mcH} \leq \frac{C e^{-c\kappa_m}}{(2+o(1))^\f{1}{2} s_m} \leq C e^{-c\kappa_m}. 
\end{equation*}

	Finally, the reverse triangle inequality gives
	\begin{equation*}
		\big|\|\mf{A}V_m\|_{\mcH}-s_m\big|\leq \|(\mf{A}-\im s_m)V_m\|_{\mcH} \leq C e^{-c\ka_m}, 
	\end{equation*}
	which, combined with $s_m^2 = \la_* \ka_m^{2-\al}$, $Ce^{-c\ka_m}\leq\f{1}{2}s_m$ for $m$ sufficiently large, and $\|V_m\|_{D(\mf{A})}^2 = 1 + \|\mf{A}V_m\|_{\mcH}^2$, establishes \eqref{12.06.4} for all sufficiently large $m$. This completes the proof of the proposition. 
\end{proof}

\begin{proof}[Proof of Theorem~\ref{12.05.T1} (iii)]
Choose $m_0\in\mathbb N^*$ so that
Proposition~\ref{12.06.P1} holds for every $m\geq m_0$.
Since $V_m\in D(\mf{A})$, the variation-of-constants formula gives
\[
S(t)V_m-e^{\im s_mt}V_m
=\int_0^t S(t-\tau)e^{\im s_m\tau}
(\mf{A}-\im s_m)V_m\,\df\tau.
\]
The contraction property and \eqref{12.06.3} therefore yield positive constants $c_*,C_*$ such that
\begin{equation}\label{12.06.7}
	\|S(t)V_m-e^{\mathrm i s_mt}V_m\|_{\mathcal H}
	\leq C_*t e^{-c_*\kappa_m},\qquad m\geq m_0.
\end{equation}
For $t\geq2$, set
\[
K(t)=\max\left\{\pi m_0,
c_*^{-1}\log(2C_*(1+t))\right\},\qquad
m(t)=\left\lceil K(t)/\pi\right\rceil.
\]
Then $m(t)\geq m_0$, and $\kappa_{m(t)}=\pi m(t)$ satisfies
\[
C_*t e^{-c_*\kappa_{m(t)}}
\leq\frac{t}{2(1+t)}<\frac12,
\qquad
\kappa_{m(t)}\leq K(t)+\pi
\leq C_\alpha\log(2+t).
\]
Consequently, $\|S(t)V_{m(t)}\|_{\mathcal H}\geq1/2$. Using the upper bound in \eqref{12.06.4}, we obtain
\[
\sup_{0\ne U\in D(\mathfrak A)}
\frac{E_U(t)}{\|U\|_{D(\mathfrak A)}^2}
\geq
\frac{E_{V_{m(t)}}(t)}{\|V_{m(t)}\|_{D(\mathfrak A)}^2}
\geq\frac{c_0}{\kappa_{m(t)}^{2-\alpha}}
\geq\frac{c_1}{[\log(2+t)]^{2-\alpha}},\qquad t\geq2.
\]
	
The upper bound in \eqref{12.05.17} is already given by \eqref{12.05.16}.
	
Next, fix $t\geq0$. By \eqref{12.06.7} and the reverse triangle inequality,
\[
\left|\|S(t)V_m\|_{\mcH}-1\right|
\leq \|S(t)V_m-e^{\im s_mt}V_m\|_{\mcH}
\leq C_*t e^{-c_*\kappa_m}\longrightarrow0
\quad\text{as }m\longrightarrow\infty.
\]
Thus $\|S(t)V_m\|_{\mcH}\longrightarrow1$. Since $\|V_m\|_{\mcH}=1$, we obtain
$\|S(t)\|_{\mcL(\mcH)}\geq1$. The contraction property gives $\|S(t)\|_{\mcL(\mcH)}=1$.

Finally, a uniform polynomial decay estimate $E_U(t)\leq C(1+t)^{-p}\|U\|_{D(\mf{A})}^2$ with $p>0$ would contradict the lower bound in \eqref{12.05.17} for large $t$. This lower bound also rules out uniform exponential stability. Note also that the same lower bounds hold for real-valued initial data: since the operator $\mf{A}$ and semigroup $S(t)$ preserve real states, and the squared energy and graph norms of a complex state $V_m = \operatorname{Re} V_m + \im \operatorname{Im} V_m$ equal the sums of those of its real and imaginary parts, at least one of $\operatorname{Re} V_m$ or $\operatorname{Im} V_m$ attains at least the same Rayleigh-type quotient.
\end{proof}

\begin{remark}\label{12.06.R1}
	The logarithmic decay estimate \eqref{12.05.16} is uniform over the unit ball of $D(\mf{A})$, rather than asserting that every individual trajectory decays at precisely this rate. For arbitrary initial data in $\mcH$, strong stability holds; however, a uniform decay bound of the form $E_U(t) \leq \psi(t) E_U(0)$ with $\psi(t) \ra 0$ as $t \ra +\iy$ cannot hold, since $\|S(t)\|_{\mcL(\mcH)}=1$ for all $t \geq 0$.
\end{remark}

\section*{Declarations}
The authors have not disclosed any competing interests and data availability.

\section*{Data availability statement}
The data that support the findings of this study are available.

\end{document}